\documentclass[11pt,a4paper]{article}
\usepackage[T1]{fontenc}
\usepackage{lmodern}
\usepackage[margin=26mm]{geometry}
\usepackage{amsmath,amssymb,amsthm,mathtools,mathrsfs}
\usepackage{microtype}
\usepackage{enumitem}
\usepackage[hidelinks]{hyperref}
\usepackage{bookmark}
\usepackage[norefs,nocites]{refcheck} 
\setlist[enumerate]{leftmargin=2.4em,itemsep=3pt,topsep=5pt}
\numberwithin{equation}{section}
\newtheorem{theorem}{Theorem}[section]
\newtheorem{proposition}[theorem]{Proposition}
\newtheorem{lemma}[theorem]{Lemma}
\theoremstyle{definition}
\newtheorem{assumption}[theorem]{Assumption}

\theoremstyle{remark}
\newtheorem{remark}[theorem]{Remark}
\newcommand{\R}{\mathbb R}
\newcommand{\N}{\mathbb N}
\newcommand{\E}{\mathbb E}
\newcommand{\Prob}{\mathbb P}
\newcommand{\cL}{\mathcal L}
\newcommand{\cP}{\mathcal P}
\newcommand{\cF}{\mathcal F}
\newcommand{\Ent}{\operatorname{Ent}}
\newcommand{\Tr}{\operatorname{Tr}}
\newcommand{\Lip}{\operatorname{Lip}}
\newcommand{\ip}[2]{\langle #1,#2\rangle}

\newcommand{\one}{\mathbf 1}
\newcommand{\Ceta}{\mathcal C_\eta}
\newcommand{\Eeta}{\mathcal E_\eta}
\hypersetup{pdfauthor={Diancong Jin},pdftitle={Large deviations of temporal averages of backward Euler--Maruyama for SDEs with bounded multiplicative noise}}
\title{Large deviations of temporal averages of backward Euler--Maruyama for SDEs with bounded multiplicative noise}
\author{Diancong Jin\\[4pt]
  \parbox[t]{0.94\textwidth}{\centering\small
    School of Mathematics and Statistics,\\
    Huazhong University of Science and Technology, Wuhan 430074, China;\\[3pt]
    Hubei Key Laboratory of Engineering Modeling and Scientific Computing,\\
    Huazhong University of Science and Technology, Wuhan 430074, China.\\[4pt]
    \href{mailto:jindc@hust.edu.cn}{\texttt{jindc@hust.edu.cn}}}}
\date{}

\begin{document}
\maketitle
\vspace{-1.5em}
\begin{abstract}
We establish a full large deviation principle for temporal averages of the backward Euler--Maruyama scheme applied to stochastic differential equations with strongly dissipative, possibly superlinear drift and bounded, uniformly elliptic multiplicative noise with diffusion coefficient \(\sigma\in C_b^4\). For bounded Lipschitz observables, whenever the step size \(\tau\) tends to zero and the physical observation time \(t_\tau=n_\tau\tau\) tends to infinity, the numerical temporal averages satisfy a large deviation principle with speed \(t_\tau\) and the same good rate function as the continuous-time averages. In the presence of multiplicative noise, strong dissipativity of the drift alone does not guarantee pathwise exponential contraction under synchronous coupling. This poses a challenge in establishing exponential equivalence between the numerical and continuous-time averages over growing time horizons. To address this challenge, we combine finite-time strong convergence and uniform exponential moment estimates with the construction of a global supersolution and a compactly supported subsolution for the discrete Feynman--Kac operators. This yields the joint-limit convergence of the scaled cumulant generating functions, allowing us to apply the G\"artner--Ellis theorem and identify the rate function with the contraction of the Donsker--Varadhan functional.
\end{abstract}


\section{Introduction and main results}
\label{sec:main}

A standard way to compute expectations with respect to the invariant measure
\(\pi\) of an ergodic diffusion \((X_t)_{t\ge0}\) is to form long-time temporal
averages along a single simulated trajectory. In practice, the diffusion is
replaced by a discrete-time numerical scheme with step size \(\tau>0\), and one
averages an observable \(h\) over \(n_\tau\) steps, corresponding to a physical
observation window of length \(t_\tau = n_\tau \tau\). While the law of large
numbers and the central limit theorem describe typical fluctuations of such
averages around \(\pi(h)\), rare deviations from the ergodic mean are governed
by a large deviation principle (LDP). Understanding whether the numerical
averages inherit the exact continuous-time large deviation rate function as
\(\tau \downarrow 0\) and \(t_\tau \to \infty\) is therefore a natural question
both for rare-event simulation and for the long-time analysis of numerical
integrators.

Several authors have studied fluctuations of numerical temporal averages
about the ergodic mean. Ganguly and Sundar~\cite{GS21} established a central
limit theorem and a moderate deviation principle for additive functionals of
Euler approximations of ergodic diffusions. For the Euler--Maruyama scheme,
Lu, Tan, and Xu~\cite{LTX22} proved a central limit theorem and a
self-normalized Cram\'er-type moderate deviation estimate. Fan, Hu, and
Xu~\cite{FHX24} obtained further Cram\'er-type estimates for both normalized
and self-normalized fluctuations. For stochastic differential equations
(SDEs) with superlinearly growing drift, Jin~\cite{Jin} proved a central
limit theorem for temporal averages of the backward Euler--Maruyama (BEM)
method. More generally, Chen, Dang, Hong, and Song~\cite{CDHS25} gave
sufficient conditions under which numerical discretizations of
time-homogeneous Markov processes preserve the strong law of large numbers
and the central limit theorem for temporal averages.

At the large deviation scale, Veretennikov~\cite{Ver03,VerMulti03}
studied temporal averages of continuously interpolated Euler approximations
for SDEs with additive noise on tori. For each fixed time step, he established
the existence of the limiting scaled cumulant generating function as the
observation time tends to infinity. He further quantified the approximation
errors in both the limiting scaled cumulant generating function and the
corresponding large deviation rate function as the time step tends to zero.
Under appropriate assumptions, the error estimates are of order
\(O(\tau^{1/2})\) in the one-dimensional setting~\cite{Ver03} and
\(O(\tau)\) in the multidimensional setting~\cite{VerMulti03}.

In this paper, we study the BEM method for SDEs with strongly
dissipative, possibly superlinear drift and bounded, uniformly elliptic
multiplicative noise. One motivation for treating the drift implicitly is
that, for some SDEs with superlinear drift, the absolute moments of the
explicit Euler--Maruyama approximation diverge at a fixed positive time
as the step size tends to zero~\cite[Theorem~2.1]{HJK}. We prove that,
for bounded Lipschitz observables, the BEM temporal averages satisfy an
LDP with speed \(t_\tau=n_\tau\tau\) and the same good rate function as
the continuous-time averages. Our setting differs from that of
\cite{Ver03,VerMulti03} in two important respects. First, we consider SDEs
on the noncompact state space \(\R^d\), allowing for superlinear drift
and multiplicative noise. Second, we establish the LDP directly in the
joint limit \(\tau\downarrow0\) and \(n_\tau\tau\to\infty\), without
imposing any further restriction on the relative rates of these two limits.

Let \(B\) be a \(D\)-dimensional standard Brownian motion and fix a
deterministic initial state \(x\in\R^d\). Consider the SDE
\begin{equation}\label{eq:sde}
 dX_t=b(X_t)\,dt+\sigma(X_t)\,dB_t,\qquad X_0=x,
 \qquad a(x)=\sigma(x)\sigma(x)^\top,
\end{equation}
whose infinitesimal generator is given by
\begin{equation}\label{eq:generator}
 \cL f(x)=b(x)\cdot\nabla f(x)
       +\frac12\Tr\!\bigl(a(x)D^2f(x)\bigr).
\end{equation}
For a step size \(\tau>0\), the BEM discretization
is defined recursively by
\begin{equation}\label{eq:bem}
 Y_{k+1}=Y_k+\tau b(Y_{k+1})+\sigma(Y_k)\Delta B_k,\qquad
 Y_0=x,\qquad \Delta B_k=B_{(k+1)\tau}-B_{k\tau}.
\end{equation}
As in \cite{Jin}, the drift is treated implicitly while the diffusion matrix is
evaluated explicitly at \(Y_k\), and we assume throughout that the implicit
equation is solved exactly at each step.

\begin{assumption}\label{ass:main}
We impose the following conditions on the coefficients and the observable.
\begin{enumerate}[label=\textup{(H\arabic*)}]
\item The drift \(b:\R^d\to\R^d\) belongs to \(C^4(\R^d)\), and there exists
\(c>0\) such that the strong dissipativity (one-sided Lipschitz) condition holds:
\begin{equation}\label{eq:monotone}
 \ip{u-v}{b(u)-b(v)}\le-c|u-v|^2,\qquad u,v\in\R^d.
\end{equation}
Moreover, there exist constants \(K>0\), \(q\ge1\), and \(q'\ge0\) such that
\begin{align}
 |b(u)-b(v)|
 &\le K(1+|u|^{q-1}+|v|^{q-1})|u-v|,\label{eq:poly}\\
 \|D^i b(u)\|&\le K(1+|u|^{q'}),\qquad 1\le i\le4.\nonumber
\end{align}
\item The diffusion coefficient \(\sigma:\R^d\to\R^{d\times D}\) belongs to
\(C_b^4(\R^d)\). In particular, there exist \(L_\sigma,M_\sigma>0\) such that
\begin{equation}\label{eq:sigma}
 \|\sigma(u)-\sigma(v)\|_{\mathrm{HS}}\le L_\sigma|u-v|,
 \qquad \sup_{u\in\R^d}\|\sigma(u)\|_{\mathrm{HS}}\le M_\sigma.
\end{equation}
Furthermore, the diffusion is uniformly elliptic: there exists \(a_0>0\) such that
\begin{equation}\label{eq:elliptic}
 a(u)\ge a_0 I_d,\qquad u\in\R^d.
\end{equation}
\item The observable \(h:\R^d\to\R^m\) is bounded and globally Lipschitz.
\end{enumerate}
\end{assumption}

Compared with \cite{Jin}, we require uniform
ellipticity \eqref{eq:elliptic}, which gives us local smoothing and irreducibility
for the continuous semigroup. On the other hand, we do not need the
quantitative trade-off \(c>(15/2)L_\sigma^2\) assumed in \cite{Jin}: any
\(c>0\) suffices here. The reason is that we only use synchronous coupling to
establish strong convergence on fixed, bounded time intervals, rather than
relying on long-time exponential contraction of synchronously coupled
trajectories.

Let \(n_\tau\in\N\) be a deterministic sequence of sample sizes, and define the
physical observation time and numerical temporal average by
\begin{equation}\label{eq:average-general}
 t_\tau=n_\tau\tau,\qquad
 A_\tau=\frac1{n_\tau}\sum_{k=0}^{n_\tau-1}h(Y_k).
\end{equation}
We denote by \(\cP(\R^d)\) the space of Borel probability measures on \(\R^d\)
equipped with the weak topology, and write \(\mu(h)=\int_{\R^d} h\,d\mu\).

\begin{theorem}[Numerical temporal-average LDP]\label{thm:main}
Suppose Assumption~\ref{ass:main} holds, and let \(\tau\downarrow0\) and
\(n_\tau\in\N\) be such that \(t_\tau=n_\tau\tau\to\infty\). Then the
temporal averages \((A_\tau)\) satisfy a full LDP on \(\R^m\) with speed
\(t_\tau\) and good convex rate function
\begin{equation}\label{eq:rate}
 I_h(z)=\inf\{J(\mu):\mu\in\cP(\R^d),\ \mu(h)=z\},
\end{equation}
where \(J\) is the continuous-time Donsker--Varadhan functional of
\eqref{eq:sde} defined in \eqref{eq:J} below, with the convention
\(\inf\emptyset = +\infty\). That is, for every Borel set \(G\subset\R^m\),
\begin{align}
 -\inf_{z\in G^\circ}I_h(z)
 &\le\liminf_{\tau\downarrow0}
       \frac1{t_\tau}\log\Prob_x(A_\tau\in G)\nonumber\\
 &\le\limsup_{\tau\downarrow0}
       \frac1{t_\tau}\log\Prob_x(A_\tau\in G)
 \le-\inf_{z\in\overline G}I_h(z).\label{eq:ldp}
\end{align}
The rate function \(I_h\) does not depend on the initial point \(x\), and its
unique zero is \(\pi(h)\), where \(\pi\) is the unique invariant probability
measure of \eqref{eq:sde}.

Equivalently, \(I_h\) is the Legendre--Fenchel transform
\begin{equation}\label{eq:LF}
 I_h(z)=\sup_{\theta\in\R^m}
          \{\ip{\theta}{z}-\Lambda_h(\theta)\},
\end{equation}
where the limiting scaled cumulant generating function
\begin{equation}\label{eq:continuous-pressure}
 \Lambda_h(\theta)
 =\lim_{T\to\infty}\frac1T
   \log\E_x\exp\left\{\int_0^T\ip{\theta}{h(X_s)}\,ds\right\}
\end{equation}
is finite, independent of \(x\), and continuously differentiable on \(\R^m\).
\end{theorem}

Let us briefly explain the main technical obstacle and our proof strategy. In
the joint limit \(\tau\downarrow0\) and \(t_\tau\to\infty\), one cannot simply
invoke a finite-time strong convergence bound to argue that \(A_\tau\) is
exponentially equivalent to the continuous-time average
\(t_\tau^{-1}\int_0^{t_\tau}h(X_s)\,ds\). For two solutions driven by the same
Brownian motion, their difference contains the stochastic integral
\(\int_0^t[\sigma(X_s^x)-\sigma(X_s^y)]\,dB_s\). For additive noise this term
vanishes, and \eqref{eq:monotone} gives
\(|X_t^x-X_t^y|\le e^{-ct}|x-y|\) almost surely. For state-dependent
\(\sigma\), \eqref{eq:monotone} alone does not guarantee this estimate, and
finite-time error bounds can grow exponentially with \(t_\tau\).

Convergence of the long-time growth rates computed at fixed step sizes
does not by itself imply convergence in the joint limit. We therefore
estimate the growth of the discrete Feynman--Kac operators uniformly
over the number of time steps. We group the steps into blocks of physical
length
\(H_\tau = \lfloor \tau^{-1}\rfloor\tau \approx 1\). For any bounded Lipschitz
potential \(g:\R^d\to\R\), let \(S_{\tau,g}\) denote the discrete Feynman--Kac
operator over one such block.

A key ingredient of our proof is the construction of a
global supersolution and a compactly supported subsolution for \(S_{\tau,g}\),
both independent of \(\tau\) for all sufficiently small time steps.
In Lemma~\ref{lem:upper}, we construct the supersolution by adding a small
multiple of an exponential Lyapunov function to a resolvent series for the
time-one Feynman--Kac operator of the diffusion. In Lemma~\ref{lem:lower},
we construct the subsolution by subtracting a small multiple of the same
Lyapunov function from the principal eigenfunction of this operator and
taking the positive part. These modifications allow us to combine locally
uniform convergence of the discrete operators with uniform weighted tail
estimates. In Proposition~\ref{prop:uniform-growth}, we use the positivity
of \(S_{\tau,g}\) to iterate the resulting inequalities and obtain two-sided
bounds on the growth of \(S_{\tau,g}^{\,k}\one\) in terms of the
continuous-time rate \(\Psi(g)\) in \eqref{eq:Psi-g}, uniformly in
\(k\) and \(\tau\). Specifically, for every \(\varepsilon>0\) and \(x\in\R^d\), there exist constants
\(0<c_{\varepsilon,x}\le C_{\varepsilon,x}<\infty\) and a threshold
\(\tau_{\varepsilon,x}>0\) such that
\begin{equation}\label{eq:comparison-overview}
 c_{\varepsilon,x}e^{k(\Psi(g)-\varepsilon)}
 \le S_{\tau,g}^{\,k}\one(x)
 \le C_{\varepsilon,x}e^{k(\Psi(g)+\varepsilon)},
 \qquad k\ge0,\quad 0<\tau\le\tau_{\varepsilon,x}.
\end{equation}
Since the constants are independent of \(k\) and \(\tau\), these bounds
yield the convergence of the scaled cumulant generating
functions in the joint limit \(\tau\downarrow0\) and \(t_\tau\to\infty\),
after accounting for the remaining steps, which span less than one unit
of physical time. Together with the differentiability of
\(\Lambda_h\), this convergence allows us to apply the G\"artner--Ellis
theorem to establish the LDP for the numerical temporal averages.
Veretennikov~\cite{Ver03,VerMulti03} used spectral perturbation
theory to estimate the difference between the principal eigenvalues of the
Feynman--Kac operators associated with the diffusion and its Euler
approximation. In contrast, the uniform bounds in
\eqref{eq:comparison-overview} allow us to establish convergence in the
joint limit without requiring a spectral analysis of the discrete
Feynman--Kac operators.

The remainder of the paper is organized as follows. In
Section~\ref{sec:estimates}, we establish uniform Gaussian-type exponential
moment bounds for both the continuous diffusion and the BEM chain, prove
finite-time strong convergence on \([0,1]\), and deduce weighted tail estimates
and locally uniform consistency for the block Feynman--Kac operators.
Section~\ref{sec:spectral} carries out the spectral analysis of the continuous
unit-time operator \(S_g\) on a weighted space of continuous functions,
establishing compactness, positivity, simplicity of the principal eigenvalue,
and the continuous differentiability of \(\Lambda_h\). To prove
\eqref{eq:comparison-overview}, we construct a global supersolution from
the resolvent of \(S_g\) and a compactly supported subsolution from its
positive principal eigenfunction. In Section~\ref{sec:ldp}, we deduce the
joint-limit cumulant convergence, apply the G\"artner--Ellis theorem to obtain
Theorem~\ref{thm:main}, identify the rate function with the contracted
Donsker--Varadhan functional, and provide a generator characterization.
Section~\ref{sec:example} illustrates the main result with a one-dimensional
diffusion with superlinear drift and nonconstant diffusion coefficient.
Finally, Section~\ref{sec:conclusion} summarizes our main findings and
discusses the scope of our results and possible extensions.

\section{Exponential estimates and finite-time strong convergence}
\label{sec:estimates}

In this section we gather the analytic and probabilistic estimates needed to
compare the BEM scheme with the continuous diffusion over a single physical
time block. A key requirement throughout is that all moment and tail constants
remain uniform for all sufficiently small step sizes \(\tau\).

\subsection{Well-posedness and exponential moments}
\label{sec:lyapunov}

By the strong dissipativity condition \eqref{eq:monotone}, the continuous map
\(-b\) is strongly monotone and therefore coercive:
\[
 \ip{x}{-b(x)} = \ip{x-0}{b(0)-b(x)} - \ip{x}{b(0)}
 \ge c|x|^2 - |b(0)||x|.
\]
By the finite-dimensional surjectivity theorem for coercive monotone operators
\cite[Theorem~2.5]{Francu}, there exists \(x_*\in\R^d\) with \(b(x_*)=0\), and
\eqref{eq:monotone} guarantees that \(x_*\) is unique. By shifting the spatial
origin to \(x_*\), as justified in Remark~\ref{rem:centering} below, we may
assume without loss of generality that
\begin{equation}\label{eq:center}
 b(0)=0,\qquad \ip{x}{b(x)}\le-c|x|^2\quad\text{for all }x\in\R^d.
\end{equation}

\begin{remark}[Reduction to a centered drift]
\label{rem:centering}
To prove Theorem~\ref{thm:main} under Assumption~\ref{ass:main}, it suffices to
work under the centered normalization \eqref{eq:center}. Indeed, let \(x_*\) be
the unique zero of \(b\), and define the shifted coefficients and observable
\[
 \widetilde b(z)=b(z+x_*),\qquad
 \widetilde\sigma(z)=\sigma(z+x_*),\qquad
 \widetilde h(z)=h(z+x_*).
\]
These functions still satisfy Assumption~\ref{ass:main} (possibly with a larger
polynomial growth constant \(K\)), and \eqref{eq:monotone} yields
\(\widetilde b(0)=0\) and \(\ip{z}{\widetilde b(z)}\le-c|z|^2\).
Moreover, the translated processes \(\widetilde X_t=X_t-x_*\) and
\(\widetilde Y_k=Y_k-x_*\), started from \(\widetilde x=x-x_*\), solve the SDE
and the BEM recursion associated with \((\widetilde b,\widetilde\sigma)\).
Since \(\widetilde h(\widetilde Y_k)=h(Y_k)\), the temporal averages coincide
identically:
\[
 \widetilde A_\tau
 :=\frac1{n_\tau}\sum_{k=0}^{n_\tau-1}\widetilde h(\widetilde Y_k)
 =\frac1{n_\tau}\sum_{k=0}^{n_\tau-1}h(Y_k)=A_\tau.
\]
Hence any LDP for \(\widetilde A_\tau\) immediately gives the same LDP for
\(A_\tau\) at the same speed.

The rate-function representations are likewise invariant under this translation.
Because \(\widetilde h(\widetilde X_t)=h(X_t)\), the exponential moments in
\eqref{eq:continuous-pressure} match at corresponding initial states, so
\(\widetilde\Lambda_{\widetilde h}(\theta)=\Lambda_h(\theta)\) and
\(\widetilde I_{\widetilde h}(z)=I_h(z)\). For the variational formula
\eqref{eq:rate}, let \(T(x)=x-x_*\) and write \(T_\#\mu\) for the pushforward
of \(\mu\in\cP(\R^d)\). Since relative entropy is invariant under invertible
measurable coordinate changes, the definition \eqref{eq:J} yields
\(\widetilde J(T_\#\mu)=J(\mu)\) and \((T_\#\mu)(\widetilde h)=\mu(h)\).
Similarly, the invariant measures satisfy \(\widetilde\pi=T_\#\pi\), whence
\(\widetilde\pi(\widetilde h)=\pi(h)\). Thus Theorem~\ref{thm:main} in the
original coordinates follows directly from the centered case \eqref{eq:center}.
\end{remark}

We now verify well-posedness of both \eqref{eq:sde} and \eqref{eq:bem}. For the
SDE, the coefficients \(b\) and \(\sigma\) are locally Lipschitz. Taking the
Lyapunov function \(V(x)=1+|x|^2\), we deduce from \eqref{eq:center} and
\eqref{eq:sigma} that
\[
 \cL V(x)=2\ip{x}{b(x)}+\|\sigma(x)\|_{\mathrm{HS}}^2
 \le -2c|x|^2+M_\sigma^2\le M_\sigma^2V(x).
\]
Since \(V(x)\to\infty\) as \(|x|\to\infty\), Khasminskii's nonexplosion
criterion \cite[Theorem~3.5]{Khasminskii} guarantees that \eqref{eq:sde} has a
unique nonexplosive strong solution for every initial condition \(x\in\R^d\).

For the BEM scheme \eqref{eq:bem}, define \(F_\tau(x)=x-\tau b(x)\) for
\(\tau>0\). By \eqref{eq:center},
\[
 \frac{\ip{x}{F_\tau(x)}}{|x|}
 \ge (1+c\tau)|x|\longrightarrow+\infty
 \qquad\text{as }|x|\to\infty,
\]
so \(F_\tau\) is continuous and coercive, and hence surjective by
\cite[Theorem~2.5]{Francu}. Furthermore, \eqref{eq:monotone} gives
\[
 \ip{x-y}{F_\tau(x)-F_\tau(y)}
 \ge (1+c\tau)|x-y|^2,\qquad x,y\in\R^d,
\]
which shows that \(F_\tau\) is injective. Thus \(F_\tau\) is a bijection, and
its inverse (the resolvent map)
\[
 R_\tau=F_\tau^{-1}=(\mathrm{Id}-\tau b)^{-1}
\]
is well defined on \(\R^d\). Setting \(\kappa_\tau=(1+c\tau)^{-1}\), applying
the strong monotonicity bound above to \(x=R_\tau(u)\) and \(y=R_\tau(v)\), and
using Cauchy--Schwarz gives
\[
 (1+c\tau)|R_\tau(u)-R_\tau(v)|^2
 \le |R_\tau(u)-R_\tau(v)|\,|u-v|.
\]
Together with \(b(0)=0\), this shows that \(R_\tau\) is a global contraction:
\begin{equation}\label{eq:resolvent}
 |R_\tau(u)-R_\tau(v)|\le\kappa_\tau|u-v|,
 \qquad R_\tau(0)=0.
\end{equation}
In particular, the BEM recursion \eqref{eq:bem} is uniquely solvable at every
step and can be written explicitly as
\[
 Y_{k+1}=R_\tau\bigl(Y_k+\sigma(Y_k)\Delta B_k\bigr).
\]

To control the tails of both \((X_t)\) and \((Y_k)\) with a single family of
Gaussian Lyapunov functions, we introduce
\[
 \alpha_*=\frac{c}{4M_\sigma^2},\qquad
 \tau_0=\min\left\{\frac12,\frac1{4c}\right\},\qquad
 V_\alpha(x)=e^{\alpha|x|^2}.
\]
Throughout the moment estimates below, we take \(0<\alpha\le\alpha_*\) and
\(0<\tau\le\tau_0\).

\begin{lemma}\label{lem:continuous-moment}
For every \(0<\alpha\le\alpha_*\), we have
\begin{equation}\label{eq:LV}
 \frac{\cL V_\alpha(x)}{V_\alpha(x)}
 =2\alpha\ip{x}{b(x)}
   +\alpha\|\sigma(x)\|_{\mathrm{HS}}^2
   +2\alpha^2|\sigma(x)^\top x|^2
 \le-c\alpha|x|^2+M_\sigma^2\alpha,
\end{equation}
and for all \(t\ge0\) and \(x\in\R^d\),
\begin{equation}\label{eq:exact-moment}
 \E_x V_\alpha(X_t)
 \le
 \exp\left\{\frac{M_\sigma^2\alpha}{c}(1-e^{-ct})\right\}
 V_{\alpha e^{-ct}}(x).
\end{equation}
\end{lemma}
\begin{proof}
Since \(\nabla V_\alpha(x) = 2\alpha V_\alpha(x)\,x\) and
\(D^2 V_\alpha(x) = 2\alpha V_\alpha(x)(I_d + 2\alpha x x^\top)\), applying
\eqref{eq:generator} gives the identity in \eqref{eq:LV}. Using
\eqref{eq:center}, \eqref{eq:sigma}, and the bound
\(|\sigma(x)^\top x|^2 \le \|\sigma(x)\|_{\mathrm{HS}}^2 |x|^2 \le M_\sigma^2 |x|^2\),
we obtain
\[
 \frac{\cL V_\alpha(x)}{V_\alpha(x)}
 \le -2c\alpha|x|^2 + \alpha M_\sigma^2 + 2\alpha^2 M_\sigma^2 |x|^2
 \le -c\alpha|x|^2 + M_\sigma^2\alpha,
\]
where the last inequality uses \(2\alpha M_\sigma^2 \le c/2 < c\). This proves
\eqref{eq:LV}.

To deduce \eqref{eq:exact-moment}, fix \(t>0\) and define the time-dependent
exponent \(\beta(u)=\alpha e^{-c(t-u)}\) for \(u\in[0,t]\). Then
\(\beta'(u)=c\beta(u)\) and \(0<\beta(u)\le\alpha_*\), so \eqref{eq:LV} implies
\[
 (\partial_u+\cL)e^{\beta(u)|x|^2}
 =\left(c\beta(u)|x|^2+\frac{\cL V_{\beta(u)}(x)}{V_{\beta(u)}(x)}\right)
  e^{\beta(u)|x|^2}
 \le M_\sigma^2\beta(u)e^{\beta(u)|x|^2}.
\]
For each integer \(n>|x|\), let \(\zeta_n=\inf\{u\ge0:|X_u|\ge n\}\) be the
first exit time from the ball of radius \(n\), and set
\[
 m_n(u)=\E_x\!\left[e^{\beta(u\wedge\zeta_n)|X_{u\wedge\zeta_n}|^2}\right].
\]
Applying It\^o's formula to \(e^{\beta(u)|X_u|^2}\) up to \(u\wedge\zeta_n\)
and taking expectations (the stopped stochastic integral has a bounded
integrand and hence zero mean), we find
\[
 \begin{aligned}
 m_n(u)
 &\le V_{\alpha e^{-ct}}(x)
   +M_\sigma^2\int_0^u\beta(v)
    \E_x\!\left[\one_{\{v<\zeta_n\}}
               e^{\beta(v)|X_v|^2}\right]\,dv\\
 &\le V_{\alpha e^{-ct}}(x)
   +M_\sigma^2\int_0^u\beta(v)m_n(v)\,dv.
 \end{aligned}
\]
Gronwall's inequality yields
\[
 m_n(t)\le
 \exp\left\{M_\sigma^2\int_0^t\beta(v)\,dv\right\}
 V_{\alpha e^{-ct}}(x).
\]
Since the solution is nonexplosive, \(\zeta_n\uparrow\infty\) almost surely as
\(n\to\infty\). Letting \(n\to\infty\) via Fatou's lemma and noting that
\(\beta(t)=\alpha\) and \(\int_0^t\beta(v)\,dv=\alpha(1-e^{-ct})/c\), we arrive
at \eqref{eq:exact-moment}. The case \(t=0\) is trivial.
\end{proof}

We next establish the discrete counterpart of Lemma~\ref{lem:continuous-moment}
for the BEM Markov chain \((Y_k)_{k\ge0}\). Let \(P_\tau\) denote its one-step
transition operator, defined for bounded or nonnegative Borel functions
\(f:\R^d\to\R\) by
\[
 P_\tau f(x)=\E_x[f(Y_1)]
 =\E\!\left[f\!\left(R_\tau(x+\sigma(x)\Delta B_0)\right)\right],
 \qquad x\in\R^d,
\]
where \(\Delta B_0\sim N(0,\tau I_D)\). By the Markov property,
\(P_\tau^k f(x)=\E_x[f(Y_k)]\) for all \(k\ge0\), with \(P_\tau^0=\mathrm{Id}\).

\begin{lemma}\label{lem:discrete-moment}
For \(0<\alpha\le\alpha_*\) and \(0<\tau\le\tau_0\), we have
\begin{equation}\label{eq:one-step}
 P_\tau V_\alpha(x)
 \le e^{2M_\sigma^2\alpha\tau}V_{\alpha\kappa_\tau}(x),
\end{equation}
and for every integer \(k\ge0\),
\begin{equation}\label{eq:iterated-moment}
 P_\tau^k V_\alpha(x)
 \le
 \exp\left\{\frac{2M_\sigma^2\alpha(1+c\tau_0)}{c}\right\}
 V_{\alpha\kappa_\tau^k}(x).
\end{equation}
\end{lemma}
\begin{proof}
Conditionally on \(Y_0=x\), set \(\xi=\sigma(x)\Delta B_0\sim N(0,\tau a(x))\).
By the contraction property \eqref{eq:resolvent},
\(|Y_1|^2\le\kappa_\tau^2|x+\xi|^2\), so
\(P_\tau V_\alpha(x)\le \E[\exp(\alpha\kappa_\tau^2|x+\xi|^2)]\).
Notice that the largest eigenvalue of \(2\alpha\kappa_\tau^2\tau a(x)\) is at
most
\[
 2\alpha\kappa_\tau^2\tau M_\sigma^2
 \le 2\cdot\frac{c}{4M_\sigma^2}\cdot 1\cdot\frac{1}{4c}\cdot M_\sigma^2
 =\frac18\le\frac12,
\]
so the matrix \(I_d-2\alpha\kappa_\tau^2\tau a(x)\) is symmetric and strictly
positive definite. Evaluating the standard Gaussian quadratic-form integral
gives
\begin{align*}
 P_\tau V_\alpha(x)
 &\le
 \det\!\bigl(I_d-2\alpha\kappa_\tau^2\tau a(x)\bigr)^{-1/2}\\
 &\quad\times
 \exp\left\{\alpha\kappa_\tau^2
 x^\top\bigl(I_d-2\alpha\kappa_\tau^2\tau a(x)\bigr)^{-1}x\right\}.
\end{align*}
Using the elementary inequality \(-\frac12\log(1-u)\le u\) for
\(0\le u\le1/2\) on each eigenvalue of \(2\alpha\kappa_\tau^2\tau a(x)\), we
bound the determinant factor by
\[
 \det\!\bigl(I_d-2\alpha\kappa_\tau^2\tau a(x)\bigr)^{-1/2}
 \le \exp\!\left\{2\alpha\kappa_\tau^2\tau\Tr a(x)\right\}
 \le e^{2M_\sigma^2\alpha\tau}.
\]
For the quadratic form in the exponent, since
\(a(x)\le M_\sigma^2 I_d\) and \(2\alpha M_\sigma^2\le c/2\), we have
\[
 \frac{\kappa_\tau^2}{1-2\alpha\kappa_\tau^2\tau M_\sigma^2}
 =\frac1{(1+c\tau)^2-2\alpha\tau M_\sigma^2}
 \le\frac1{1+2c\tau+c^2\tau^2-\frac12 c\tau}
 \le\frac1{1+c\tau}=\kappa_\tau.
\]
Combining these two bounds establishes \eqref{eq:one-step}.

Iterating \eqref{eq:one-step} with the decreasing sequence of exponents
\(\alpha,\alpha\kappa_\tau,\ldots,\alpha\kappa_\tau^{k-1}\in(0,\alpha_*]\)
yields, for every \(k\ge1\),
\[
 P_\tau^kV_\alpha(x)
 \le
 \exp\left\{2M_\sigma^2\alpha\tau
       \sum_{j=0}^{k-1}\kappa_\tau^j\right\}
 V_{\alpha\kappa_\tau^k}(x).
\]
Summing the geometric series gives
\[
 \tau\sum_{j=0}^{k-1}\kappa_\tau^j
 \le\frac{\tau}{1-\kappa_\tau}=\frac{1+c\tau}{c}\le\frac{1+c\tau_0}{c},
\]
which proves \eqref{eq:iterated-moment}; the case \(k=0\) is immediate.
\end{proof}

From now on, we write \(X_t^x\) for the solution of \eqref{eq:sde} started at
\(X_0^x=x\), and \(Y_k^{x,\tau}\) for the \(k\)-th BEM iterate \eqref{eq:bem}
with step size \(\tau\) and \(Y_0^{x,\tau}=x\). Since \(|y|^p\) is dominated by
a constant multiple of \(V_{\alpha_*}(y)\) for every \(p\ge1\),
Lemmas~\ref{lem:continuous-moment} and \ref{lem:discrete-moment} immediately
yield uniform polynomial moment bounds on compact sets of initial states: for
every compact \(K\subset\R^d\) and \(p\ge1\),
\begin{equation}\label{eq:all-moments}
 \sup_{x\in K,\ t\ge0}\E|X_t^x|^p
 +\sup_{\substack{x\in K,\ 0<\tau\le\tau_0\\k\ge0}}
       \E|Y_k^{x,\tau}|^p<\infty.
\end{equation}

\subsection{Finite-time strong convergence}
\label{sec:consistency}

To compare the continuous and discrete processes on the unit interval
\([0,1]\), it is convenient to introduce a continuous-time interpolation of
\(F_\tau(Y_k)=Y_k-\tau b(Y_k)\) rather than of \(Y_k\) itself; this aligns the
implicit drift term with an adapted integral and makes It\^o's formula directly
applicable.

\begin{lemma}[Finite-time strong convergence]\label{lem:strong}
For every compact \(K\subset\R^d\), there exists a constant \(C_K<\infty\) such
that, for all \(0<\tau\le\tau_0\),
\begin{equation}\label{eq:strong}
 \sup_{x\in K}\sup_{0\le t\le1}
 \E\left|X_t^x-Y_{\lfloor t/\tau\rfloor}^{x,\tau}\right|^2
 \le C_K\tau.
\end{equation}
\end{lemma}
\begin{proof}
Let \(t_k=k\tau\), and define a continuous adapted interpolation
of \((F_\tau(Y_k))_{k\ge0}\) by
\begin{equation}\label{eq:Z-interpolation}
 Z_t^\tau=x-\tau b(x)
 +\int_0^t b(Y_{\lfloor s/\tau\rfloor})\,ds
 +\int_0^t \sigma(Y_{\lfloor s/\tau\rfloor})\,dB_s.
\end{equation}
Comparing \eqref{eq:Z-interpolation} with the BEM recursion
\(Y_{k+1}-\tau b(Y_{k+1})=Y_k+\sigma(Y_k)\Delta B_k\), we see by induction that
\(Z_{t_k}^\tau=Y_k-\tau b(Y_k)\) at every grid point \(t_k\). Consequently,
for \(t\in[t_k,t_{k+1}]\),
\begin{equation}\label{eq:Z-local}
 Z_t^\tau-Y_k
 =-\bigl(\tau-(t-t_k)\bigr)b(Y_k)+\sigma(Y_k)(B_t-B_{t_k}).
\end{equation}
Since \(0\le\tau-(t-t_k)\le\tau\), the polynomial growth \eqref{eq:poly} of
\(b\), the uniform moment bounds \eqref{eq:all-moments}, and the boundedness of
\(\sigma\) imply that for every \(p\ge2\),
\begin{equation}\label{eq:Z-local-moment}
 \sup_{x\in K,\ 0\le t\le1}
 \E|Z_t^\tau-Y_{\lfloor t/\tau\rfloor}|^p
 \le C_{K,p}\tau^{p/2}.
\end{equation}
In particular, all fixed moments of \(Z_t^\tau\) are also bounded uniformly in
\(x\in K\), \(t\in[0,1]\), and \(0<\tau\le\tau_0\).

Now define the drift and diffusion residuals
\[
 r_b(t)=b(Z_t^\tau)-b(Y_{\lfloor t/\tau\rfloor}),\qquad
 r_\sigma(t)=\sigma(Z_t^\tau)-\sigma(Y_{\lfloor t/\tau\rfloor}).
\]
Applying H\"older's inequality with \eqref{eq:poly},
\eqref{eq:sigma}, and \eqref{eq:Z-local-moment} for \(p=4\), and using
\eqref{eq:all-moments} and the uniform moment bounds for \(Z_t^\tau\), we obtain
\begin{equation}\label{eq:residuals}
 \sup_{x\in K,\ 0\le t\le1}
 \E\bigl(|r_b(t)|^2+\|r_\sigma(t)\|_{\mathrm{HS}}^2\bigr)
 \le C_K\tau.
\end{equation}

Let \(E_t=X_t-Z_t^\tau\). Then \(E_0=\tau b(x)\) and
\[
 dE_t=\bigl[b(X_t)-b(Z_t^\tau)+r_b(t)\bigr]\,dt
 +\bigl[\sigma(X_t)-\sigma(Z_t^\tau)+r_\sigma(t)\bigr]\,dB_t.
\]
It\^o's formula and the preceding moment bounds show that
\(t\mapsto\E|E_t|^2\) is absolutely continuous and that, for almost every
\(t\in(0,1)\),
\begin{align*}
 \frac{d}{dt}\E|E_t|^2
 &=2\E\ip{E_t}{b(X_t)-b(Z_t^\tau)}
   +2\E\ip{E_t}{r_b(t)}\\
 &\quad+\E\bigl\|\sigma(X_t)-\sigma(Z_t^\tau)+r_\sigma(t)\bigr\|_{\mathrm{HS}}^2.
\end{align*}
Using \eqref{eq:monotone} on the first term, Young's inequality
\(2\ip{E_t}{r_b(t)}\le |E_t|^2+|r_b(t)|^2\) on the second, and
\(\|A+B\|_{\mathrm{HS}}^2\le 2\|A\|_{\mathrm{HS}}^2+2\|B\|_{\mathrm{HS}}^2\)
together with \eqref{eq:sigma} on the third, we get for almost every \(t\in(0,1)\)
\[
 \frac{d}{dt}\E|E_t|^2
 \le(-2c+1+2L_\sigma^2)\E|E_t|^2
 +\E|r_b(t)|^2+2\E\|r_\sigma(t)\|_{\mathrm{HS}}^2.
\]
Since \(|E_0|^2=\tau^2|b(x)|^2\le C_K\tau^2\) on \(K\), Gronwall's inequality
and \eqref{eq:residuals} yield
\[
 \sup_{x\in K,\ 0\le t\le1}\E|X_t-Z_t^\tau|^2\le C_K\tau.
\]
Combining this with \eqref{eq:Z-local-moment} (for \(p=2\)) gives
\eqref{eq:strong}.
\end{proof}

\subsection{Weighted Feynman--Kac estimates}

For a bounded Borel measurable potential \(g:\R^d\to\R\), we introduce the
one-step discrete tilted operator \(Q_{\tau,g}\) and the continuous-time
Feynman--Kac semigroup \(\mathsf P_t^g\) by
\begin{align}
 Q_{\tau,g}f(x)
 &=e^{\tau g(x)}P_\tau f(x),\label{eq:Q}\\
 \mathsf P_t^g f(x)
 &=\E_x\!\left[
 e^{\int_0^t g(X_s)\,ds}f(X_t)\right].\label{eq:FK}
\end{align}
For \(t\ge0\) and \(x\in\R^d\), the Feynman--Kac kernel \(\mathsf P_t^g(x,dy)\)
is the finite positive measure defined on each Borel set \(A\subseteq\R^d\) by
\[
 \mathsf P_t^g(x,A):=(\mathsf P_t^g\one_A)(x)
 =\E_x\!\left[e^{\int_0^t g(X_s)\,ds}\,\one_{\{X_t\in A\}}\right].
\]

Rather than comparing a single step \(Q_{\tau,g}\) with \(\mathsf P_\tau^g\),
we group \(\ell_\tau=\lfloor\tau^{-1}\rfloor\) discrete steps into a block of
physical duration \(H_\tau=\ell_\tau\tau\) close to \(1\), and define the
corresponding block operators
\begin{equation}\label{eq:blocks}
 \ell_\tau=\lfloor\tau^{-1}\rfloor,\qquad
 H_\tau=\ell_\tau\tau,\qquad
 S_{\tau,g}=Q_{\tau,g}^{\,\ell_\tau},\qquad
 S_g=\mathsf P_1^g.
\end{equation}
For every integer \(n\ge1\) and every bounded or nonnegative Borel function
\(f:\R^d\to\R\), the discrete Feynman--Kac formula reads
\begin{equation}\label{eq:Q-iterate}
 Q_{\tau,g}^{\,n}f(x)
 =\E_x\!\left[
 \exp\!\left\{\tau\sum_{j=0}^{n-1}g(Y_j)\right\}f(Y_n)
 \right].
\end{equation}
For bounded \(f\), the case \(n=1\) follows from \eqref{eq:Q}. The induction
step follows by replacing \(f\) with \(Q_{\tau,g}f\) and applying the Markov
property at step \(n\). Monotone convergence extends the formula to
nonnegative \(f\). Taking \(n=\ell_\tau\) in \eqref{eq:Q-iterate} gives
\begin{equation}\label{eq:block-expectation}
 S_{\tau,g}f(x)
 =\E_x\!\left[
 \exp\!\left\{\tau\sum_{j=0}^{\ell_\tau-1}g(Y_j)\right\}
 f(Y_{\ell_\tau})\right].
\end{equation}
For \(0<\tau\le\tau_0\le1/2\), we have \(\frac12\le H_\tau\le1\) and
\(H_\tau\to1\) as \(\tau\downarrow0\). Moreover, using the elementary bound
\(\log(1+u)\ge u/(1+u)\) for \(u>0\), we see that the contraction factor over
one block is uniformly bounded away from \(1\):
\begin{equation}\label{eq:rho}
 \kappa_\tau^{\ell_\tau}
 =\exp\bigl\{-\ell_\tau\log(1+c\tau)\bigr\}
 \le\exp\left\{-\frac{cH_\tau}{1+c\tau}\right\}
 \le\rho:=\exp\left\{-\frac{c}{2(1+c\tau_0)}\right\}<1.
\end{equation}

We now fix a weight exponent \(\eta\) strictly between \(\rho\alpha_*/2\) and
\(\alpha_*/2\):
\begin{equation}\label{eq:weights}
 \eta=\frac{1+\rho}{4}\alpha_*.
\end{equation}
Note that \(0<\rho\alpha_*/2<\eta<\alpha_*/2<\alpha_*\), and that \(\eta\)
depends only on \(c,M_\sigma\), not on \(g\) or \(\tau\). This choice of
\(\eta\) ensures both that the operators strictly contract the weight
\(V_\eta\) at infinity and that we still have room to dominate \(V_\eta\) by
the stronger weight \(V_{\alpha_*/2}\) when truncating outside large balls.

\begin{lemma}[Uniform weighted bounds]\label{lem:weighted}
For every bounded Borel measurable function \(g:\R^d\to\R\), there exists a
constant \(C_g<\infty\) such that, for all \(\alpha\in\{\eta,\alpha_*/2\}\)
and \(0<\tau\le\tau_0\),
\begin{equation}\label{eq:block-V}
 S_{\tau,g}V_\alpha(x)\le C_g V_{\rho\alpha}(x),\qquad
 S_gV_\alpha(x)\le C_g V_{\rho\alpha}(x).
\end{equation}
Consequently, every operator
\(S\in\{S_g\}\cup\{S_{\tau,g}:0<\tau\le\tau_0\}\) satisfies the output and
input tail estimates
\begin{align}
 \frac{S V_\eta(x)}{V_\eta(x)}
 &\le C_g e^{-(1-\rho)\eta|x|^2},\label{eq:output-tail}\\
 \frac{S(V_\eta\one_{\{|\,\cdot\,|>R\}})(x)}{V_\eta(x)}
 &\le C_g e^{-(\alpha_*/2-\eta)R^2},
 \qquad R>0.\label{eq:input-tail}
\end{align}
\end{lemma}
\begin{proof}
Since \(|g|\le\|g\|_\infty\) and \(H_\tau\le1\), the representation
\eqref{eq:block-expectation} gives
\(S_{\tau,g}V_\alpha(x)\le e^{\|g\|_\infty}P_\tau^{\ell_\tau}V_\alpha(x)\).
Applying \eqref{eq:iterated-moment} together with \eqref{eq:rho} yields the
first inequality in \eqref{eq:block-V}. The second follows in the same way from
\eqref{eq:exact-moment}, since \(e^{-c}<\rho\).

Dividing \eqref{eq:block-V} (with \(\alpha=\eta\)) by \(V_\eta(x)\) immediately
gives \eqref{eq:output-tail}. For \eqref{eq:input-tail}, observe that
\(V_\eta(y)\one_{\{|y|>R\}}\le e^{-(\alpha_*/2-\eta)R^2}V_{\alpha_*/2}(y)\).
Applying \eqref{eq:block-V} with \(\alpha=\alpha_*/2\) and using
\[
 \frac{V_{\rho\alpha_*/2}(x)}{V_\eta(x)}
 =e^{-(\eta-\rho\alpha_*/2)|x|^2}\le1
\]
gives \eqref{eq:input-tail}.
\end{proof}

We work on the following weighted spaces of continuous functions:
\begin{equation}\label{eq:spaces}
 \begin{split}
 \Ceta&=\{f\in C(\R^d):\|f\|_\eta:=\sup_{x\in\R^d} |f(x)|/V_\eta(x)<\infty\},\\
 \Eeta&=\{f\in\Ceta:f(x)/V_\eta(x)\to0\text{ as }|x|\to\infty\}.
 \end{split}
\end{equation}
The map \(f\mapsto f/V_\eta\) is an isometric isomorphism between \(\Eeta\) and
\(C_0(\R^d)\) (continuous functions vanishing at infinity, equipped with the
supremum norm). Hence \(\Eeta\) is a Banach space closed under pointwise maxima
and minima. Note that \(\one\in\Eeta\), whereas \(V_\eta\in\Ceta\setminus\Eeta\).
By \eqref{eq:one-step}, \eqref{eq:exact-moment}, and Lemma~\ref{lem:weighted},
the positive kernel operators \(P_\tau\), \(Q_{\tau,g}\), \(\mathsf P_t^g\),
\(S_{\tau,g}\), and \(S_g\) are all well defined on \(\Ceta\) for
\(0<\tau\le\tau_0\) and \(t\ge0\).

\begin{lemma}[Locally uniform weighted consistency]\label{lem:FK-consistency}
For every bounded and globally Lipschitz function \(g:\R^d\to\R\), every
\(f\in\Ceta\), and every compact set \(K\subset\R^d\),
\begin{equation}\label{eq:FK-consistency}
 \lim_{\tau\downarrow0}
 \sup_{x\in K}|S_{\tau,g}f(x)-S_gf(x)|=0.
\end{equation}
\end{lemma}
\begin{proof}
Let \(C_c(\R^d)\) denote the space of continuous real-valued functions on
\(\R^d\) with compact support. We first consider \(f\in C_c(\R^d)\). Using
\eqref{eq:block-expectation}, we rewrite the discrete exponent as a Riemann sum
integral:
\[
 S_{\tau,g}f(x)=
 \E_x\!\left[
 \exp\!\left\{\int_0^{H_\tau}g(Y_{\lfloor s/\tau\rfloor})\,ds\right\}
 f(Y_{\ell_\tau})\right].
\]
We compare \(Y_{\ell_\tau}\) with \(X_1\) by splitting at \(X_{H_\tau}\):
Lemma~\ref{lem:strong} gives \(\E|Y_{\ell_\tau}-X_{H_\tau}|^2\le C_K\tau\)
uniformly on \(K\), while \(0\le 1-H_\tau<\tau\), boundedness of \(\sigma\),
and the uniform moment bounds \eqref{eq:all-moments} on \(b(X_s)\) yield
\(\E|X_1-X_{H_\tau}|^2\le C_K\tau\). Hence
\[
 \sup_{x\in K}\E|Y_{\ell_\tau}-X_1|^2\le C_K\tau.
\]
For the exponential weights, Cauchy--Schwarz and Lemma~\ref{lem:strong} give
\begin{align*}
 &\E\!\left|
 \int_0^{H_\tau}g(Y_{\lfloor s/\tau\rfloor})\,ds
 -\int_0^1g(X_s)\,ds\right|\\
 &\qquad\le
 \Lip(g)\int_0^{H_\tau}
 \E|Y_{\lfloor s/\tau\rfloor}-X_s|\,ds
 +\|g\|_\infty(1-H_\tau)
 \le C_{K,g}\sqrt{\tau}
\end{align*}
uniformly for \(x\in K\). Since the exponential function is Lipschitz on
\([-\|g\|_\infty,\|g\|_\infty]\) and \(f\in C_c(\R^d)\) is bounded and
uniformly continuous, we conclude that
\(\sup_{x\in K}|S_{\tau,g}f(x)-S_gf(x)|\to0\) as \(\tau\downarrow0\).

For a general \(f\in\Ceta\), take a continuous cutoff \(\chi_R\) satisfying
\(0\le\chi_R\le1\), \(\chi_R=1\) on \(\{|x|\le R\}\), and \(\chi_R=0\) outside
\(\{|x|\le R+1\}\). Splitting \(f=\chi_Rf+(1-\chi_R)f\), we have
\(|(1-\chi_R)f|\le\|f\|_\eta V_\eta\one_{\{|\,\cdot\,|>R\}}\), so
\eqref{eq:input-tail} bounds both discarded tail terms uniformly on \(K\) and
in \(0<\tau\le\tau_0\) by
\[
 \|f\|_\eta C_g\sup_{x\in K}V_\eta(x)\,
          e^{-(\alpha_*/2-\eta)R^2}.
\]
Applying the compactly supported case to \(\chi_Rf\) and then letting
\(R\to\infty\) completes the proof.
\end{proof}

\begin{remark}\label{rem:no-norm-consistency}
Lemma~\ref{lem:FK-consistency} provides pointwise convergence of \(S_{\tau,g}f\)
to \(S_gf\) on each fixed test function \(f\in\Ceta\), locally uniformly in the
starting point \(x\). We never need convergence of \(S_{\tau,g}\) to \(S_g\) in
operator norm on \(\Eeta\).
\end{remark}

\section{Spectral analysis and uniform comparison}
\label{sec:spectral}

We first establish compactness of the unit-time Feynman--Kac operator
\(S_g=\mathsf P_1^g\) on \(\Eeta\) and simplicity of its principal eigenvalue.
In Section~\ref{sec:comparison}, we use the resolvent and the positive
principal eigenfunction of \(S_g\) to bound the iterates of \(S_{\tau,g}\)
from above and below, respectively.

\subsection{The principal eigenvalue and differentiability of \texorpdfstring{\(\Lambda_h\)}{Λₕ}}
\label{subsec:continuous}

Throughout this subsection, \(g:\R^d\to\R\) denotes a fixed bounded and globally Lipschitz potential unless otherwise specified, and recall \(S_g=\mathsf P_1^g\).

\begin{lemma}[Local equicontinuity and irreducibility]\label{lem:kernel}
Suppose that \(b\) and \(\sigma\) satisfy \textup{(H1)} and \textup{(H2)}
of Assumption~\ref{ass:main}, and let \(g:\R^d\to\R\) be bounded and globally
Lipschitz.
\begin{enumerate}[label=\textup{(\roman*)},ref=(\roman*)]
\item\label{it:equicont} For every compact set \(K\subset\R^d\) and \(0<\delta<T\),
\[
 \lim_{r\downarrow0}\,
 \sup_{\substack{x,y\in K,\ |x-y|\le r\\ t\in[\delta,T]}}
 \ \sup_{\|f\|_\infty\le1}
 \bigl|\mathsf P_t^g f(x)-\mathsf P_t^g f(y)\bigr|=0,
\]
where \(f\) ranges over bounded Borel functions on \(\R^d\).
In particular, \(\mathsf P_t^g\) is strong Feller for every \(t>0\).
\item\label{it:support} For every \(t>0\), \(x\in\R^d\), and nonempty open set \(O\subset\R^d\),
\[
 \mathsf P_t^g(x,O)\ge e^{-t\|g\|_\infty}\Prob_x(X_t\in O)>0.
\]
\end{enumerate}
\end{lemma}

\begin{proof}
To prove \textup{\ref{it:equicont}}, we localize the drift so that parabolic
estimates for bounded coefficients apply.

For \(R>0\), let \(B_R=\{x\in\R^d:|x|<R\}\) and denote by \(\vartheta_R=\inf\{t\ge0:X_t\notin B_R\}\) the first exit time from \(B_R\). Applying It\^o's formula to \(|X_t|^2\) up to \(t\wedge\vartheta_R\) and using \eqref{eq:center} and \eqref{eq:sigma}, we obtain for every \(x\in B_R\) and \(t\ge0\),
\[
R^2\Prob_x(\vartheta_R\le t)
\le \E_x|X_{t\wedge\vartheta_R}|^2
=|x|^2+\E_x\int_0^{t\wedge\vartheta_R}\bigl(2\ip{X_u}{b(X_u)}+\|\sigma(X_u)\|_{\mathrm{HS}}^2\bigr)\,du
\le |x|^2+M_\sigma^2 t.
\]
Fix a smooth cutoff \(\psi_R\in C_c^\infty(\R^d;[0,1])\) equal to \(1\) on \(\overline{B_R}\) and \(0\) outside \(B_{R+1}\), and set \(b_R=\psi_R b\in C_b^4(\R^d;\R^d)\) while keeping \(\sigma\) unchanged. Driven by the same Brownian motion \(B\), the diffusion \(X^{(R)}\) with drift \(b_R\) has bounded \(C_b^4\) coefficients, satisfies uniform ellipticity \eqref{eq:elliptic}, and coincides with \(X\) up to time \(\vartheta_R\) almost surely by local pathwise uniqueness. Writing \(\mathsf P_t^{g,R}\) for the Feynman--Kac semigroup of \(X^{(R)}\), the integrands in \(\mathsf P_t^{g,R}f(x)\) and \(\mathsf P_t^g f(x)\) agree on \(\{\vartheta_R>t\}\) and are bounded in modulus by \(e^{T\|g\|_\infty}\|f\|_\infty\) for \(0\le t\le T\). Hence, for every compact set \(K\subset B_R\), every \(0\le t\le T\), and every bounded Borel function \(f\),
\begin{equation}\label{eq:loc-error}
\sup_{x\in K}
|\mathsf P_t^{g,R}f(x)-\mathsf P_t^g f(x)|
\le 2e^{T\|g\|_\infty}\|f\|_\infty\sup_{x\in K}\Prob_x(\vartheta_R\le t)
\le 2e^{T\|g\|_\infty}\|f\|_\infty
\frac{\sup_{x\in K}|x|^2+M_\sigma^2 T}{R^2}.
\end{equation}

Let \(\cL_R\) be the generator of \(X^{(R)}\).
For fixed \(R\), the coefficients \(a,b_R\) belong to \(C_b^4\),
\(a\) is uniformly elliptic, and \(g\) is bounded and Lipschitz.
By \cite[Chapter~6, Theorems~4.5, 4.6 and 5.3]{Friedman}, the fundamental
solution \(p_R^g\) of \(\partial_t-\cL_R-g\) represents
\(\mathsf P_t^{g,R}\) on \(C_c(\R^d)\) and satisfies, for \(0<t\le T\),
\[
 |\nabla_x p_R^g(t,x,z)|
 \le C t^{-(d+1)/2}\exp\bigl(-c_1|x-z|^2/t\bigr).
\]
Since the two finite measures \(\mathsf P_t^{g,R}(x,dz)\) and
\(p_R^g(t,x,z)\,dz\) agree on \(C_c(\R^d)\), they coincide by the
uniqueness part of the Riesz--Markov representation theorem. Hence,
for every bounded Borel function \(f\),
\[
 \mathsf P_t^{g,R}f(x)=\int_{\R^d}p_R^g(t,x,z)f(z)\,dz.
\]
Integrating the gradient bound
in \(z\) yields \(\int_{\R^d}|\nabla_x p_R^g(t,x,z)|\,dz\le Ct^{-1/2}\).
Hence, for \(0<\delta<T\),
\[
 \sup_{\delta\le t\le T}\;\sup_{\|f\|_\infty\le1}
 \bigl|\mathsf P_t^{g,R}f(x)-\mathsf P_t^{g,R}f(y)\bigr|
 \le C_{\delta,T,R}|x-y|,\qquad x,y\in\R^d,
\]
where the second supremum is over bounded Borel functions.
Given \(\varepsilon>0\), first use \eqref{eq:loc-error} to choose \(R\) so that the uniform localization
error on \(K\) is less than \(\varepsilon/3\), then choose \(r>0\) with
\(C_{\delta,T,R}r<\varepsilon/3\). For \(x,y\in K\) with \(|x-y|<r\), the two
localization errors and the Lipschitz estimate give
\(\bigl|\mathsf P_t^g f(x)-\mathsf P_t^g f(y)\bigr|
 \le 2\varepsilon/3+C_{\delta,T,R}|x-y|<\varepsilon\).
The same \(r\) works for all \(t\in[\delta,T]\) and all \(f\) with
\(\|f\|_\infty\le1\), proving equicontinuity on \(K\).
In particular, \(\mathsf P_t^g\) maps bounded Borel functions into continuous functions (the strong Feller property), and at \(t=1\), for every compact set \(K\subset\R^d\), the family
\begin{equation}\label{eq:elliptic-smoothing}
	\{S_g f|_K:f\in C_b(\R^d),\ \|f\|_\infty\le1\}
\end{equation}
is equicontinuous. Setting \(g\equiv0\) gives the same uniform equicontinuity for the Markov semigroup \(\mathsf P_t^0\) over \(t\in[\delta,T]\).

To prove \textup{\ref{it:support}}, fix \(x\in\R^d\), \(t>0\), and a nonempty open set \(O\).
Take a ball \(U\) with \(\overline U\subset O\) and a bounded connected smooth domain
\(D\supset\{x\}\cup\overline U\). The Dirichlet heat kernel \(p_D\) is the transition density of \(X\)
killed at \(\vartheta_D=\inf\{s\ge0:X_s\notin D\}\).
That is, for every \(x\in D\), \(t>0\), and Borel set \(A\subset D\),
\[
 \Prob_x(X_t\in A,\,t<\vartheta_D)=\int_A p_D(t,x,y)\,dy.
\]
For fixed \(x\in D\), set \(u(s,y)=p_D(s,x,y)\). By the adjoint equation for the
Dirichlet Green function \cite[Chapter~III, \S7]{Friedman64}, \(u\) satisfies
the forward Kolmogorov equation in the terminal variable \(y\),
\[
 \partial_s u=\cL_y^*u
 =\frac12\sum_{i,j=1}^d\partial_{y_i y_j}\bigl(a_{ij}(y)u\bigr)
  -\sum_{i=1}^d\partial_{y_i}\bigl(b_i(y)u\bigr),
 \qquad (s,y)\in(0,\infty)\times D.
\]
The equation is uniformly parabolic by \eqref{eq:elliptic}, and its zeroth-order
coefficient \(c_0\) is bounded on \(D\). For sufficiently large \(C\),
\(w=e^{Cs}u\ge0\) satisfies \(\partial_s w-(\cL_y^*-c_0)w=(C+c_0)w\ge0\).
If \(u(t,y_0)=0\) for some \(t>0\) and \(y_0\in D\), the strong parabolic
minimum principle \cite[Chapter~6, Theorem~3.2]{Friedman} applied to \(w\)
and the connectedness of \(D\) imply \(u=0\) on \((0,t)\times D\).
Since \(x\in D\), path continuity gives \(\vartheta_D>0\) almost surely and hence
\[
 \int_D u(s,y)\,dy=\Prob_x(s<\vartheta_D)\longrightarrow1
 \qquad\text{as }s\downarrow0.
\]
This contradiction shows that \(p_D(t,x,y)>0\) for every \(t>0\) and \(x,y\in D\).
Since the ball \(U\subset O\) has positive volume,
\[
 \Prob_x(X_t\in O)\ge\Prob_x(X_t\in U,\,t<\vartheta_D)
 =\int_U p_D(t,x,y)\,dy>0.
\]
The bound \(e^{\int_0^t g(X_s)\,ds}\ge e^{-t\|g\|_\infty}\) and the definition
of \(\mathsf P_t^g(x,O)\) now give \textup{\ref{it:support}}.
\end{proof}

For a bounded linear operator \(T\) on a Banach space, we write \(r(T)\)
for its spectral radius.

\begin{lemma}[Compactness and positivity]\label{lem:compact}
The restriction of \(S_g\) to \(\Eeta\) is a compact positive operator. If
\(f\in\Eeta\) is nonnegative and not identically zero, then \(S_gf(x)>0\) for
every \(x\in\R^d\). Moreover, \(r(S_g)>0\).
\end{lemma}
\begin{proof}
Recall that \(f\mapsto f/V_\eta\) identifies \(\Eeta\) isometrically with \(C_0(\R^d)\). A subset \(\mathcal W\subset C_0(\R^d)\) is relatively compact in the supremum norm  if and only if \(\mathcal W\) is uniformly bounded, equicontinuous on every compact set \(K\subset\R^d\), and vanishes uniformly at infinity.

Consider the image \(\mathcal W=\{w_f=(S_g f)/V_\eta:f\in\Eeta,\,\|f\|_\eta\le1\}\). For any \(\|f\|_\eta\le1\), we have \(|f|\le V_\eta\), so \eqref{eq:output-tail} gives
\[
|w_f(x)|=\frac{|S_gf(x)|}{V_\eta(x)}
\le \frac{S_g V_\eta(x)}{V_\eta(x)}
\le C_g e^{-(1-\rho)\eta|x|^2},\qquad x\in\R^d.
\]
Because \((1-\rho)\eta>0\), this inequality shows simultaneously that \(\mathcal W\) is uniformly bounded and that \(\sup_{\|f\|_\eta\le1}|w_f(x)|\to0\) as \(|x|\to\infty\). Once continuity of \(S_g f\) is checked, this also confirms \(S_g(\Eeta)\subset\Eeta\).

To verify equicontinuity on an arbitrary compact set \(K\subset\R^d\), let \(\chi_R\) be the continuous cutoff from the proof of Lemma~\ref{lem:FK-consistency}. For fixed \(R>0\), the truncated functions \(\{\chi_R f:\|f\|_\eta\le1\}\) belong to \(C_b(\R^d)\) with common supremum bound \(\sup_{|y|\le R+1}V_\eta(y)<\infty\), so \eqref{eq:elliptic-smoothing} implies that \(\{S_g(\chi_R f)|_K:\|f\|_\eta\le1\}\) is equicontinuous. Meanwhile, the remainder is controlled uniformly on \(K\) by \eqref{eq:input-tail}:
\[
\sup_{\|f\|_\eta\le1}\sup_{x\in K}
|S_g((1-\chi_R)f)(x)|
\le C_g\Bigl(\sup_{x\in K} V_\eta(x)\Bigr)e^{-(\alpha_*/2-\eta)R^2}\longrightarrow0
\qquad\text{as }R\to\infty.
\]
A standard \(3\varepsilon\) argument therefore shows that \(\{S_g f|_K:\|f\|_\eta\le1\}\) is equicontinuous (and in particular each \(S_g f\) is continuous). Multiplying by the smooth bounded function \(1/V_\eta\) on \(K\) preserves equicontinuity, proving that \(\mathcal W\) is relatively compact in \(C_0(\R^d)\) and hence that \(S_g:\Eeta\to\Eeta\) is compact.

Next, if \(f\in\Eeta\) is nonnegative and not identically zero, continuity implies \(f\ge c_0\one_O\) for some \(c_0>0\) and some nonempty open set \(O\subset\R^d\); since \(S_g=\mathsf P_1^g\), Lemma~\ref{lem:kernel}\textup{\ref{it:support}} (with \(t=1\)) gives \(S_g f(x)\ge c_0 S_g\one_O(x)\mathrel{=}c_0\mathsf P_1^g(x,O)>0\) for every \(x\in\R^d\).

Finally, \eqref{eq:spaces} gives \(\one\in\Eeta\) and \(\|\one\|_\eta=1\).
Since \(g\) is bounded, \eqref{eq:FK} yields
\[
 S_g\one(x)
 =\E_x\!\left[\exp\left\{\int_0^1 g(X_s)\,ds\right\}\right]
 \ge e^{-\|g\|_\infty},\qquad x\in\R^d.
\]
Since \(S_g\) is positive, iteration gives
\(S_g^k\one\ge e^{-k\|g\|_\infty}\one\) for every \(k\ge1\). Hence
\[
 \|S_g^k\|_{\Eeta\to\Eeta}
 \ge \|S_g^k\one\|_\eta \ge e^{-k\|g\|_\infty}.
\]
Gelfand's spectral radius formula \cite[Chapter~III, \S6.2, (6.13)]{Kato} therefore yields
\[
 r(S_g)=\lim_{k\to\infty}\|S_g^k\|_{\Eeta\to\Eeta}^{1/k}
 \ge e^{-\|g\|_\infty}>0.\qedhere
\]
\end{proof}

\begin{remark}[Bounded continuous potentials]\label{rem:continuous-potentials}
Although we assume \(g\) is Lipschitz for the numerical consistency in
Lemma~\ref{lem:FK-consistency}, all continuous-operator results in this section
extend to arbitrary \(g\in C_b(\R^d)\). To obtain the time-one consequence
\eqref{eq:elliptic-smoothing} of Lemma~\ref{lem:kernel}\textup{\ref{it:equicont}}
for these potentials, we use the Duhamel (Feynman--Kac perturbation) identity
for bounded Borel \(f\),
\[
 \mathsf P_1^g f=\mathsf P_1^0 f+
 \int_0^1\mathsf P_s^0\bigl(g\,\mathsf P_{1-s}^g f\bigr)\,ds.
\]
The integral over \([0,\delta]\) has
supremum norm at most \(\delta\|g\|_\infty e^{\|g\|_\infty}\|f\|_\infty\),
while on \([\delta,1]\) Lemma~\ref{lem:kernel}\textup{\ref{it:equicont}}
with \(g=0\) gives a common modulus of continuity on each compact \(K\),
uniformly in \(s\) and over inputs with a common supremum norm bound. Choosing \(\delta\)
small first and then using that modulus yields equicontinuity. The same argument
applies on \([0,t]\) for any fixed \(t>0\). The weighted estimates of
Lemma~\ref{lem:weighted} and the lower bound in the proof of
Lemma~\ref{lem:kernel}\textup{\ref{it:support}} use only the boundedness of \(g\).
\end{remark}

We now apply Krein--Rutman theory to extract the principal eigenvalue and
determine the long-time exponential growth rate of \(S_g^k\).

\begin{lemma}[Simple dominant eigenvalue]\label{lem:principal}
There exist a strictly positive eigenfunction \(\phi_g\in\Eeta\) and a positive
dual eigenfunctional \(\nu_g\in\Eeta^*\), normalized by \(\nu_g(\phi_g)=1\),
such that
\[
 S_g\phi_g=r(S_g)\phi_g,\qquad \nu_g S_g=r(S_g)\nu_g.
\]
The eigenvalue \(r(S_g)\) is algebraically simple, and every other spectral value
of \(S_g\) has modulus strictly less than \(r(S_g)\). In particular, for every
\(f\in\Eeta\),
\begin{equation}\label{eq:spectral-limit}
 \frac{S_g^k f}{r(S_g)^k}\longrightarrow \phi_g\nu_g(f)
 \quad\text{in }\Eeta\text{ as }k\to\infty.
\end{equation}
\end{lemma}
\begin{proof}
Since \(\Eeta\simeq C_0(\R^d)\) has a reproducing positive cone and \(S_g:\Eeta\to\Eeta\) is a compact positive operator with spectral radius \(r(S_g)>0\), the Krein--Rutman theorem \cite[Chapter~V]{Schaefer} furnishes a nonzero nonnegative right eigenfunction \(\phi_g\in\Eeta\) and a nonzero nonnegative dual functional \(\nu_g\in\Eeta^*\) corresponding to the eigenvalue \(r(S_g)\). By Lemma~\ref{lem:compact}, \(\phi_g(x)=(S_g\phi_g)(x)/r(S_g)>0\) for every \(x\in\R^d\). Under the isometric identification \(\Eeta\simeq C_0(\R^d)\) and the Riesz--Markov theorem, any positive functional on \(\Eeta\) takes the form \(f\mapsto\int_{\R^d}(f/V_\eta)\,d\widetilde\nu=\int_{\R^d}f\,d\nu_g\) for a finite positive Borel measure \(\widetilde\nu\), meaning that \(\nu_g(dx)=V_\eta(x)^{-1}\widetilde\nu(dx)\) is a positive Borel measure satisfying \(\nu_g(V_\eta)=\widetilde\nu(\R^d)<\infty\). We also write \(\nu_g\) for the nonzero positive measure representing this functional, so that \(\nu_g(\one)=\nu_g(\R^d)>0\). For every nonzero \(f\in\Eeta\) with \(f\ge0\), Lemma~\ref{lem:compact} gives \(S_g f>0\) everywhere, and because \(\nu_g\) is a nonzero measure, \(\nu_g(f)=\nu_g(S_g f)/r(S_g)>0\). In particular, \(\nu_g(\phi_g)>0\), so we may rescale \(\nu_g\) to achieve \(\nu_g(\phi_g)=1\). For each Borel set \(A\subset\R^d\), define
\(\mu(A)=\int_{\R^d} S_g(x,A)\,\nu_g(dx)\).
Since \(\one\in\Eeta\), we have \(\mu(\R^d)=\nu_g(S_g\one)=r(S_g)\nu_g(\one)<\infty\).
For every \(f\in C_c(\R^d)\subset\Eeta\),
\[
 \int_{\R^d}f\,d\mu=\nu_g(S_g f)=r(S_g)\int_{\R^d}f\,d\nu_g.
\]
By the uniqueness part of the Riesz--Markov theorem, \(\mu=r(S_g)\nu_g\).
Consequently, \(\nu_g(S_g f)=r(S_g)\nu_g(f)\) for every nonnegative Borel function \(f\).

To check geometric and algebraic simplicity as well as absence of other eigenvalues on the circle \(|\lambda|=r(S_g)\), we introduce the Doob \(h\)-transform Markov kernel
\[
K_g(x,dy)
=\frac{\phi_g(y)}{r(S_g)\phi_g(x)}S_g(x,dy).
\]
The identity \(S_g\phi_g=r(S_g)\phi_g\) gives \(K_g(x,\R^d)=1\) for every \(x\).
For every nonempty open set \(O\subset\R^d\), Lemma~\ref{lem:kernel}\textup{\ref{it:support}}
at \(t=1\) gives \(S_g(x,O)>0\). Since \(\phi_g>0\),
\[
 K_g(x,O)=\frac{1}{r(S_g)\phi_g(x)}\int_O\phi_g(y)\,S_g(x,dy)>0.
\]
Thus \(K_g(x,\cdot)\) has full support for every \(x\).
The measure \(\widetilde\pi_g(dx)=\phi_g(x)\nu_g(dx)\) is a probability measure
by the normalization \(\nu_g(\phi_g)=1\). For every Borel set \(A\), the eigenmeasure
identity applied to \(\phi_g\one_A\) gives
\[
 \int_{\R^d}K_g(x,A)\,\widetilde\pi_g(dx)
 =\frac{\nu_g\bigl(S_g(\phi_g\one_A)\bigr)}{r(S_g)}=\widetilde\pi_g(A),
\]
so \(\widetilde\pi_g\) is invariant for \(K_g\). Suppose \(v\in\Eeta\) is any real eigenfunction satisfying \(S_g v=r(S_g) v\), and set \(u=v/\phi_g\in C(\R^d)\). Then \(|v|\in\Eeta\) shows \(u\in L^1(\widetilde\pi_g)\) (indeed, \(\int|u|\,d\widetilde\pi_g=\nu_g(|v|)<\infty\)), and \(K_g u=u\) pointwise. Applying Jensen's inequality with the strictly convex, linearly growing function \(F(t)=\sqrt{1+t^2}\) gives \(F(u(x))\le(K_g F(u))(x)\) for all \(x\in\R^d\), with both sides integrable under \(\widetilde\pi_g\). Since \(\widetilde\pi_g\) is \(K_g\)-invariant, integrating both sides against \(\widetilde\pi_g\) yields equality of their integrals, forcing \(F(u(x))=(K_g F(u))(x)\) for \(\widetilde\pi_g\)-almost every \(x\). Fixing one such point \(x_0\), strict convexity of \(F\) implies that \(u(y)=u(x_0)\) for \(K_g(x_0,\cdot)\)-almost every \(y\); full support of \(K_g(x_0,\cdot)\) and continuity of \(u\) then force \(u\) to be constant on all of \(\R^d\). Thus \(v\) is a scalar multiple of \(\phi_g\), and taking real and imaginary parts shows that the geometric eigenspace at \(r(S_g)\) is one-dimensional over \(\mathbb C\).

If \(r(S_g)\) had a nontrivial generalized eigenvector, there would exist \(v\) in the complexified space with \((S_g-r(S_g)I)v=\phi_g\). Applying \(\nu_g\) to both sides yields \(0=(\nu_g S_g-r(S_g)\nu_g)(v)=\nu_g(\phi_g)=1\), a contradiction; hence \(r(S_g)\) is algebraically simple.

Next, suppose \(S_g v=\lambda v\) for some complex eigenvalue \(\lambda\) with \(|\lambda|=r(S_g)\) and nonzero \(v\). Taking moduli gives \(r(S_g)|v(x)|=|S_g v(x)|\le(S_g|v|)(x)\). Pairing the nonnegative function \(S_g|v|-r(S_g)|v|\in\Eeta\) with the strictly positive functional \(\nu_g\) yields \(\nu_g(S_g|v|-r(S_g)|v|)=0\), so \(S_g|v|=r(S_g)|v|\) everywhere. By geometric simplicity, \(|v|=c\phi_g\) for some \(c>0\); rescaling \(v\), we may assume \(|v|=\phi_g\), so \(w=v/\phi_g\) is continuous with \(|w|\equiv1\) and satisfies \(\int K_g(x,dy)w(y)=\lambda w(x)/r(S_g)\). Multiplying by \(\overline{\lambda w(x)/r(S_g)}\) and taking real parts gives
\[
\int_{\R^d}K_g(x,dy)\,\operatorname{Re}\bigl(\overline{\lambda w(x)/r(S_g)}\,w(y)\bigr)=1.
\]
Since \(K_g(x,\cdot)\) is a probability measure with full support, \(w\) is continuous, and \(\operatorname{Re}(\bar\zeta z)\le1\) for unit complex numbers \(\zeta,z\) with equality if and only if \(z=\zeta\), it follows that \(w(y)=\lambda w(x)/r(S_g)\) for all \(y\in\R^d\). Setting \(y=x\) gives \(\lambda=r(S_g)\). Because \(S_g\) is compact, its nonzero spectrum consists of isolated eigenvalues, so the remaining spectrum lies inside a disc of radius strictly smaller than \(r(S_g)\). Splitting \(\Eeta\) via the Riesz spectral projection onto \(\operatorname{span}\{\phi_g\}\) and applying the spectral radius formula on the complementary invariant subspace yields \eqref{eq:spectral-limit}.
\end{proof}

Since the constant function \(\one\) belongs to \(\Eeta\) and satisfies \(\nu_g(\one)>0\), evaluating \eqref{eq:spectral-limit} at \(f=\one\) shows that \(\frac{S_g^k\one(x)}{r(S_g)^k}\to\phi_g(x)\nu_g(\one)>0\) and therefore
\[
\lim_{k\to\infty}\frac1k\log S_g^k\one(x)=\log r(S_g),\qquad x\in\R^d.
\]
For arbitrary real times \(T=k+s\) with \(k=\lfloor T\rfloor\in\N_0\) and \(0\le s<1\), the semigroup property of the Feynman--Kac operators gives \(\mathsf P_T^g\one=S_g^k(\mathsf P_s^g\one)\). Since \(e^{-\|g\|_\infty}\one\le\mathsf P_s^g\one\le e^{\|g\|_\infty}\one\), positivity of \(S_g^k\) gives
\[
e^{-\|g\|_\infty}S_g^k\one(x)
\le\mathsf P_T^g\one(x)
\le e^{\|g\|_\infty} S_g^k\one(x).
\]
Since \(k/T\to1\), taking logarithms and dividing by \(T\) gives
\begin{equation}\label{eq:Psi-g}
 \Psi(g):=\log r(S_g)
 =\lim_{T\to\infty}\frac1T\log\E_x e^{\int_0^Tg(X_s)\,ds},
 \qquad x\in\R^d.
\end{equation}
In particular, \(|\Psi(g)|\le\|g\|_\infty\).

For \(\theta\in\R^m\), let \(h_\theta(x)=\ip{\theta}{h(x)}\). The unit-time
Feynman--Kac representation gives
\[
 S_{h_\theta} f(x)=\E_x\!\left[e^{\ip{\theta}{H}}f(X_1)\right],
 \qquad H=\int_0^1 h(X_s)\,ds .
\]

\begin{lemma}\label{lem:scgf-c1}
The function \(\Lambda_h(\theta)=\Psi(h_\theta)=\log r(S_{h_\theta})\) is
continuously differentiable on \(\R^m\). Take the eigenfunction and dual
eigenfunctional from Lemma~\ref{lem:principal} with \(g=h_\theta\) and
\(\nu_{h_\theta}(\phi_{h_\theta})=1\). For every \(v\in\R^m\),
\[
 D\Lambda_h(\theta)[v]=\frac{\nu_{h_\theta}(A_\theta[v]\phi_{h_\theta})}{r(S_{h_\theta})},
 \qquad
 (A_\theta[v]f)(x)=\E_x\!\left[e^{\ip{\theta}{H}}\ip{v}{H}f(X_1)\right].
\]
\end{lemma}
\begin{proof}
We work on the real Banach space \(\Eeta\). Since \(|H|\le\|h\|_\infty\),
Taylor's formula gives
\[
 \bigl|e^{\ip{v}{H}}-1-\ip{v}{H}\bigr|\le C|v|^2,\qquad |v|\le1.
\]
For \(f\in\Eeta\), we have \(|f|\le\|f\|_\eta V_\eta\). Using
\eqref{eq:block-V} in the last step, we obtain
\[
 \begin{aligned}
 \left|\big[(S_{h_{\theta+v}}-S_{h_\theta})f-A_\theta[v]f\big](x)\right|
   &\le C|v|^2\bigl(S_{h_\theta}|f|\bigr)(x)\\
   &\le C|v|^2\|f\|_\eta\bigl(S_{h_\theta}V_\eta\bigr)(x)\\
   &\le C_\theta|v|^2\|f\|_\eta V_{\rho\eta}(x).
 \end{aligned}
\]
Since \(V_{\rho\eta}\le V_\eta\), dividing by \(V_\eta(x)\) and taking the
supremum over \(x\in\R^d\) yields
\begin{equation}\label{eq:quadratic-remainder}
 \|(S_{h_{\theta+v}}-S_{h_\theta})f-A_\theta[v]f\|_\eta
       \le C_\theta |v|^2\|f\|_\eta .
\end{equation}
For fixed \(v\), the difference quotients
\((S_{h_{\theta+tv}}f-S_{h_\theta}f)/t\) belong to \(\Eeta\) by
Lemma~\ref{lem:compact} and converge in the weighted norm to \(A_\theta[v]f\).
Thus \(A_\theta[v]f\in\Eeta\). Using
\(|\ip{v}{H}|\le |v|\|h\|_\infty\) in the same weighted estimate gives
\(\|A_\theta[v]\|_{\Eeta\to\Eeta}\le C_\theta|v|\).
Since \(A_\theta[v]\) is linear in \(v\), the remainder bound above proves
that \(\theta\mapsto S_{h_\theta}\) is Fr\'echet differentiable in operator
norm with derivative \(v\mapsto A_\theta[v]\).

We next prove continuity of the normalized eigenfunctions. We may further
assume that \(\|\phi_{h_\theta}\|_\eta=1\) for every \(\theta\in\R^m\), since replacing
\(\phi_{h_\theta}\) and \(\nu_{h_\theta}\) by \(a\phi_{h_\theta}\) and
\(a^{-1}\nu_{h_\theta}\), respectively, for any \(a>0\), preserves both
the normalization \(\nu_{h_\theta}(\phi_{h_\theta})=1\) and the expression
for the derivative. Comparing the exponential weights in \eqref{eq:Psi-g} gives
\[
 |\log r(S_{h_{\theta+v}})-\log r(S_{h_\theta})|
 \le \|h_{\theta+v}-h_\theta\|_\infty
 \le \|h\|_\infty |v|.
\]
Thus \(r(S_{h_{\theta+v}})\to r(S_{h_\theta})>0\) as \(v\to0\).
Write the eigenvalue equation as
\begin{equation}\label{eq:eigen-increment}
 r(S_{h_{\theta+v}})\phi_{h_{\theta+v}}
 =S_{h_\theta}\phi_{h_{\theta+v}}
  +(S_{h_{\theta+v}}-S_{h_\theta})\phi_{h_{\theta+v}}.
\end{equation}
Along any sequence \(v_n\to0\), the first term on the right has a convergent
subsequence by the compactness of \(S_{h_\theta}\) (Lemma~\ref{lem:compact}),
and the second tends to zero by continuity in operator norm. Along this
subsequence, \(\phi_{h_{\theta+v_n}}\) therefore converges in \(\Eeta\).
Passing to the limit in the eigenvalue equation shows that the limit is a
nonnegative eigenfunction of norm one at \(r(S_{h_\theta})\). Since
\(r(S_{h_\theta})\) is a simple eigenvalue by Lemma~\ref{lem:principal},
the nonnegativity and normalization of the limit imply that it must equal
\(\phi_{h_\theta}\).
Hence \(\phi_{h_{\theta+v}}\to\phi_{h_\theta}\) in \(\Eeta\) as \(v\to0\).

Applying the fixed dual eigenfunctional \(\nu_{h_\theta}\) to
\eqref{eq:eigen-increment} and using
\(\nu_{h_\theta}S_{h_\theta}=r(S_{h_\theta})\nu_{h_\theta}\), we obtain
\[
 \begin{aligned}
 \bigl(r(S_{h_{\theta+v}})-r(S_{h_\theta})\bigr)
    \nu_{h_\theta}(\phi_{h_{\theta+v}})
 &=\nu_{h_\theta}\bigl((S_{h_{\theta+v}}-S_{h_\theta})
             \phi_{h_{\theta+v}}\bigr)\\
 &=\nu_{h_\theta}\bigl(A_\theta[v]\phi_{h_{\theta+v}}\bigr)+O(|v|^2),
 \end{aligned}
\]
where the last equality follows from \eqref{eq:quadratic-remainder}, the boundedness of
\(\nu_{h_\theta}\), and the normalization \(\|\phi_{h_{\theta+v}}\|_\eta=1\). Moreover,
\[
 \bigl|\nu_{h_\theta}\bigl(A_\theta[v](\phi_{h_{\theta+v}}-\phi_{h_\theta})\bigr)\bigr|
 \le C_\theta |v|\|\phi_{h_{\theta+v}}-\phi_{h_\theta}\|_\eta=o(|v|).
\]
Since \(\nu_{h_\theta}(\phi_{h_{\theta+v}})\to\nu_{h_\theta}(\phi_{h_\theta})=1\)
and \(\nu_{h_\theta}(A_\theta[v]\phi_{h_\theta})=O(|v|)\), dividing by
\(\nu_{h_\theta}(\phi_{h_{\theta+v}})\) gives
\[
 r(S_{h_{\theta+v}})-r(S_{h_\theta})
 =\nu_{h_\theta}\bigl(A_\theta[v]\phi_{h_\theta}\bigr)+o(|v|).
\]
The chain rule for the logarithm now gives the stated derivative of
\(\Lambda_h\). Finally, H\"older's inequality in \eqref{eq:Psi-g} shows that
\(\Lambda_h\) is convex. Since it is finite and differentiable throughout
\(\R^m\), it is continuously differentiable
\cite[Corollary~25.5.1]{Rockafellar}.
\end{proof}

\subsection{Uniform comparison for the numerical blocks}
\label{sec:comparison}

Fix a bounded Lipschitz potential \(g\). By Lemma~\ref{lem:compact},
\(r(S_g)>0\). To prove \eqref{eq:comparison-overview}, we construct a
supersolution and a subsolution for \(S_{\tau,g}\) that are independent
of \(\tau\) for all sufficiently small step sizes. Positivity then allows
us to iterate the two inequalities over any number of blocks.

\begin{lemma}[A global supersolution]\label{lem:upper}
For every \(r_+>r(S_g)\), there exist a continuous function \(\Phi\in\Ceta\) with
\(\Phi\ge1\) and a threshold \(\tau_+>0\) such that
\begin{equation}\label{eq:upper-barrier}
 S_{\tau,g}\Phi\le r_+\Phi
 \quad\text{on }\R^d,\qquad 0<\tau\le\tau_+.
\end{equation}
Consequently,
\begin{equation}\label{eq:upper-growth}
 S_{\tau,g}^{\,k}\one(x)\le r_+^k\Phi(x),\qquad k\ge0.
\end{equation}
\end{lemma}
\begin{proof}
To allow for the approximation error when passing from \(S_g\)
to \(S_{\tau,g}\) on compact sets, we first seek
\(\varphi\ge\one\) such that \(r_+\varphi-S_g\varphi\)
is bounded below by a positive constant. Setting this difference equal to
\(r_+\one\) gives the fixed point equation
\[
 \varphi=\one+r_+^{-1}S_g\varphi.
\]
Iteration from zero yields the partial sums of the Neumann series below.
By the spectral radius formula,
\[
 \lim_{j\to\infty}
 \bigl\|r_+^{-j}S_g^j\bigr\|_{\Eeta\to\Eeta}^{1/j}
 =\frac{r(S_g)}{r_+}<1.
\]
Hence, the Neumann series
\[
 \varphi=\sum_{j=0}^\infty r_+^{-j}S_g^j\one
\]
converges in \(\Eeta\). Clearly \(\varphi\ge1\),
and shifting the index gives the exact resolvent identity
\begin{equation}\label{eq:resolvent-barrier}
 S_g\varphi=r_+(\varphi-\one).
\end{equation}
By \eqref{eq:resolvent-barrier} and Lemma~\ref{lem:FK-consistency}, the
inequality \(S_{\tau,g}\varphi\le r_+\varphi\) holds on
any fixed compact set for sufficiently small \(\tau\). However,
Lemma~\ref{lem:FK-consistency} only provides locally uniform convergence,
and \(\varphi/V_\eta\) vanishes at infinity. To obtain a global supersolution,
we therefore add a small multiple of \(V_\eta\) to \(\varphi\), which allows
us to exploit the uniform tail estimate \eqref{eq:output-tail}.

Put \(L=\|\varphi\|_\eta\). First note that
\[
 D_+=\sup_{x\in\R^d}\bigl(S_g V_\eta(x)-r_+V_\eta(x)\bigr)<\infty,
\]
because \eqref{eq:output-tail} ensures \(S_gV_\eta(x)\le r_+V_\eta(x)\) outside
a sufficiently large ball, while \eqref{eq:block-V} bounds \(S_gV_\eta\) on that
ball. Choose \(\delta>0\) small enough that \(\delta D_+\le r_+/4\), and define
\[
 \Phi=\varphi+\delta V_\eta\in\Ceta.
\]
Using \eqref{eq:resolvent-barrier}, we obtain, for every \(x\in\R^d\),
\begin{equation}\label{eq:upper-margin}
 r_+\Phi(x)-S_g\Phi(x)
 =r_++\delta\bigl(r_+V_\eta(x)-S_gV_\eta(x)\bigr)
 \ge r_+-\delta D_+\ge\frac{3r_+}{4}.
\end{equation}

For the discrete operator, Lemma~\ref{lem:weighted} yields
\[
 S_{\tau,g}\Phi(x)
 \le(L+\delta)S_{\tau,g} V_\eta(x)
 \le (L+\delta)C_g V_{\rho\eta}(x).
\]
Since \(\rho<1\), we can choose \(R>0\) (independently of \(\tau\)) large
enough that \((L+\delta)C_g V_{\rho\eta}(x)\le r_+\delta V_\eta(x)\) for all
\(|x|>R\). For \(|x|>R\), this immediately gives
\(S_{\tau,g}\Phi(x)\le r_+\delta V_\eta(x)\le r_+\Phi(x)\).
On the compact ball \(\{|x|\le R\}\), applying Lemma~\ref{lem:FK-consistency}
to the fixed function \(\Phi\in\Ceta\) gives a threshold \(\tau_+>0\) such that
\[
 \sup_{|x|\le R}|S_{\tau,g}\Phi(x)-S_g\Phi(x)|\le\frac{r_+}{2},
 \qquad 0<\tau\le\tau_+.
\]
Combining this with \eqref{eq:upper-margin} yields
\(S_{\tau,g}\Phi\le S_g\Phi+r_+/2\le r_+\Phi\) on \(\{|x|\le R\}\) as well,
establishing \eqref{eq:upper-barrier} globally. Finally, since \(\one\le\Phi\)
and \(S_{\tau,g}\) is a positive operator, induction on \(k\) gives
\eqref{eq:upper-growth}.
\end{proof}

\begin{lemma}[A compactly supported subsolution]\label{lem:lower}
Fix \(0<r_-<r(S_g)\) and a nonempty compact set \(K\subset\R^d\). There exist
\(v\in C_c(\R^d)\) with \(0\le v\le1\) and \(\inf_K v>0\), together with a
threshold \(\tau_->0\), such that
\begin{equation}\label{eq:lower-barrier}
 S_{\tau,g} v\ge r_-v
 \quad\text{on }\R^d,\qquad 0<\tau\le\tau_-.
\end{equation}
Consequently,
\begin{equation}\label{eq:lower-growth}
 S_{\tau,g}^{\,k}\one(x)\ge r_-^k v(x),\qquad k\ge0.
\end{equation}
\end{lemma}
\begin{proof}
Let \(\phi_g\in\Eeta\) be the strictly positive eigenfunction from
Lemma~\ref{lem:principal}, so that \(S_g\phi_g=r(S_g)\phi_g\).
Since \(r_-<r(S_g)\), we have \(S_g\phi_g>r_-\phi_g\).
However, \(\phi_g\) need not be bounded, and the locally uniform convergence
in Lemma~\ref{lem:FK-consistency} does not directly yield the corresponding
inequality for \(S_{\tau,g}\) on the whole space. We therefore seek a
compactly supported subsolution by modifying \(\phi_g\). For \(\delta>0\), set
\[
 v_\delta=(\phi_g-\delta V_\eta)_+.
\]
Since \(\phi_g/V_\eta\) vanishes at infinity by \eqref{eq:spaces}, we have
\(v_\delta\in C_c(\R^d)\). Moreover, \eqref{eq:output-tail} gives
\(S_gV_\eta/V_\eta\to0\) as \(|x|\to\infty\). Thus
\(S_gV_\eta(x)-r_-V_\eta(x)\le0\) outside a sufficiently large ball. On the closed
ball, \(S_gV_\eta\) is bounded by \eqref{eq:block-V} and \(\phi_g\) has a
positive minimum. Hence
\[
 D_-:=\sup_{x\in\R^d}
 \frac{S_gV_\eta(x)-r_-V_\eta(x)}{\phi_g(x)}<\infty.
\]
Choose \(\delta>0\) so small that
\[
 \delta<\min_{x\in K}\frac{\phi_g(x)}{V_\eta(x)},
 \qquad \delta D_-<r(S_g)-r_-.
\]
The first inequality gives \(\inf_K v_\delta>0\). Since
\(v_\delta\ge\phi_g-\delta V_\eta\) everywhere, the positivity of \(S_g\) gives,
for every \(x\) satisfying \(v_\delta(x)>0\),
\[
 \begin{aligned}
 S_gv_\delta(x)-r_-v_\delta(x)
 &\ge \bigl(r(S_g)-r_-\bigr)\phi_g(x)
       -\delta\bigl(S_gV_\eta(x)-r_-V_\eta(x)\bigr)\\
 &\ge \bigl(r(S_g)-r_--\delta D_-\bigr)\phi_g(x)>0.
 \end{aligned}
\]
At points where \(v_\delta(x)=0\), Lemma~\ref{lem:compact} gives
\(S_gv_\delta(x)>0\). Thus \(S_gv_\delta>r_-v_\delta\) everywhere.

Set \(v=v_\delta/\|v_\delta\|_\infty\) and \(F=\operatorname{supp}v\).
Then \(0\le v\le1\) and \(\inf_K v>0\). By continuity and compactness,
\[
 \min_{x\in F}\bigl(S_gv(x)-r_-v(x)\bigr)>0.
\]
Applying \eqref{eq:FK-consistency} in Lemma~\ref{lem:FK-consistency}
to \(v\) on \(F\), we obtain \(S_{\tau,g}v\to S_gv\) uniformly on \(F\).
Hence \(S_{\tau,g}v\ge r_-v\) on \(F\) for all sufficiently small
\(\tau>0\). Outside \(F\), the same inequality follows from \(v=0\) and
positivity of \(S_{\tau,g}\). This proves \eqref{eq:lower-barrier}.
Iterating and using \(v\le\one\), we obtain
\(S_{\tau,g}^{\,k}\one\ge S_{\tau,g}^{\,k}v\ge r_-^kv\), as claimed
in \eqref{eq:lower-growth}.
\end{proof}

\begin{proposition}[Bounds uniform in the number of blocks]
\label{prop:uniform-growth}
For every \(\varepsilon>0\) and every nonempty compact set \(K\subset\R^d\), there exist
constants \(0<c_{\varepsilon,K}\le C_{\varepsilon,K}<\infty\) and a threshold
\(\tau_{\varepsilon,K}>0\) such that
\begin{equation}\label{eq:uniform-growth}
 c_{\varepsilon,K}e^{k(\Psi(g)-\varepsilon)}
 \le S_{\tau,g}^{\,k}\one(x)
 \le C_{\varepsilon,K}e^{k(\Psi(g)+\varepsilon)}
\end{equation}
for all \(x\in K\), all integers \(k\ge0\), and all
\(0<\tau\le\tau_{\varepsilon,K}\).
\end{proposition}
\begin{proof}
Since \(r(S_g)=e^{\Psi(g)}\) by \eqref{eq:Psi-g}, we apply
Lemmas~\ref{lem:upper} and \ref{lem:lower} with
\(r_\pm=e^{\Psi(g)\pm\varepsilon}\). For fixed \(g\), the resulting function
\(\Phi\) depends on \(\varepsilon\), while \(v\) depends on both
\(\varepsilon\) and \(K\). Both functions are independent of \(\tau\) and \(k\).
Setting
\[
 c_{\varepsilon,K}=\inf_K v>0,\qquad
 C_{\varepsilon,K}=\sup_K\Phi<\infty,\qquad
 \tau_{\varepsilon,K}=\min\{\tau_+,\tau_-\},
\]
we obtain \eqref{eq:uniform-growth}.
\end{proof}

The weight \(V_\eta\) plays two roles in \eqref{eq:uniform-growth}. Adding
\(\delta V_\eta\) to the resolvent series controls the upper bound at
infinity. Subtracting \(\delta V_\eta\) from \(\phi_g\) and taking the
positive part gives a subsolution with compact support. In both cases,
we need the convergence in \eqref{eq:FK-consistency} only on a fixed
compact set.

\section{The large deviation principle and its rate function}
\label{sec:ldp}

With Proposition~\ref{prop:uniform-growth} in hand, we can pass directly to the
joint-limit cumulant generating function, apply the G\"artner--Ellis theorem to
obtain the LDP, and identify its rate function with the continuous-time
Donsker--Varadhan functional.

\subsection{Joint-limit cumulant convergence and the LDP}
\label{sec:joint}

\begin{proposition}[Joint-limit cumulant convergence]\label{prop:joint}
For every bounded Lipschitz function \(g:\R^d\to\R\), every fixed \(x\in\R^d\),
and every sequence with \(\tau\downarrow0\) and \(t_\tau=n_\tau\tau\to\infty\),
\begin{equation}\label{eq:joint}
 \lim_{\tau\downarrow0}\frac1{t_\tau}
 \log\E_x\!\left[\exp\left\{\tau\sum_{j=0}^{n_\tau-1}g(Y_j)\right\}\right]
 =\Psi(g).
\end{equation}
Moreover, the convergence is locally uniform in \(x\).
\end{proposition}
\begin{proof}
Recalling from \eqref{eq:blocks} that \(\ell_\tau=\lfloor\tau^{-1}\rfloor\), write
\[
 n_\tau=k_\tau\ell_\tau+j_\tau,\qquad
 k_\tau\in\N_0,\quad 0\le j_\tau<\ell_\tau.
\]
Then
\[
 t_\tau=k_\tau H_\tau+j_\tau\tau,
\]
where \(0\le j_\tau\tau<1\) and \(H_\tau\to1\), so
\(k_\tau/t_\tau\to1\) as \(\tau\downarrow0\). Applying \eqref{eq:Q-iterate}
with \(n=n_\tau\) and \(f=\one\), and using \eqref{eq:blocks}, we obtain
\[
 \E_x\!\left[\exp\left\{\tau\sum_{j=0}^{n_\tau-1}g(Y_j)\right\}\right]
 =Q_{\tau,g}^{\,n_\tau}\one(x)
 =S_{\tau,g}^{\,k_\tau}Q_{\tau,g}^{\,j_\tau}\one(x).
\]
Since \(|g|\le\|g\|_\infty\) and \(j_\tau\tau<1\), it follows from
\eqref{eq:Q-iterate} that
\[
 e^{-\|g\|_\infty}\le Q_{\tau,g}^{\,j_\tau}\one\le e^{\|g\|_\infty}.
\]
This also holds when \(j_\tau=0\), since \(Q_{\tau,g}^0\one=\one\).
Fixing a compact set \(K\subset\R^d\) and \(\varepsilon>0\),
Proposition~\ref{prop:uniform-growth} yields, for all \(x\in K\) and
\(0<\tau\le\tau_{\varepsilon,K}\),
\begin{align*}
 \log c_{\varepsilon,K}-\|g\|_\infty
       +k_\tau(\Psi(g)-\varepsilon)
 &\le\log Q_{\tau,g}^{\,n_\tau}\one(x)\\
 &\le\log C_{\varepsilon,K}+\|g\|_\infty
       +k_\tau(\Psi(g)+\varepsilon).
\end{align*}
Dividing by \(t_\tau\), letting \(\tau\downarrow0\) (so that
\(k_\tau/t_\tau\to1\) while the constant terms vanish), and then letting
\(\varepsilon\downarrow0\) proves \eqref{eq:joint} uniformly on \(K\).
\end{proof}

\begin{proposition}[LDP in convex-dual form]\label{prop:GE}
Under the assumptions of Theorem~\ref{thm:main}, the temporal averages
\((A_\tau)\) satisfy a full LDP on \(\R^m\) with speed \(t_\tau\) and good
convex rate function
\[
 \widehat I_h(z)
 =\sup_{\theta\in\R^m}
       \{\ip{\theta}{z}-\Lambda_h(\theta)\}.
\]
\end{proposition}
\begin{proof}
For \(\theta\in\R^m\), let \(h_\theta=\ip{\theta}{h}\). Then
\[
 t_\tau\ip{\theta}{A_\tau}
 =\tau\sum_{j=0}^{n_\tau-1}h_\theta(Y_j),
\]
so Proposition~\ref{prop:joint} gives
\[
 \lim_{\tau\downarrow0}\frac1{t_\tau}
 \log\E_x\!\left[e^{t_\tau\ip{\theta}{A_\tau}}\right]
 =\Psi(h_\theta)=\Lambda_h(\theta)
\]
for every \(\theta\in\R^m\). By Lemma~\ref{lem:scgf-c1}, \(\Lambda_h\)
is finite and continuously differentiable on \(\R^m\). Hence, it is
essentially smooth and lower semicontinuous. The G\"artner--Ellis
theorem \cite[Theorem~2.3.6]{DZ} therefore yields the full LDP with good convex
rate function \(\widehat I_h\).
\end{proof}

In particular, for \(n_\tau=N_\tau=\lfloor\tau^{-2}\rfloor\),
corresponding to the scaling considered in \cite[Theorem~3.2]{Jin},
we have \(t_\tau\sim\tau^{-1}\). Hence,
Proposition~\ref{prop:GE} implies that \((A_\tau)\) satisfies the LDP
with speed \(\tau^{-1}\) and the same rate function \(\widehat I_h\).
Moreover, since \(0\le\tau^{-1}-t_\tau<\tau\) and \(A_\tau\) is bounded,
Proposition~\ref{prop:joint} yields
\begin{equation}\label{eq:tau-cumulant}
 \lim_{\tau\downarrow0}\tau
 \log\E_x\!\left[e^{\ip{\theta}{A_\tau}/\tau}\right]
 =\Lambda_h(\theta),\qquad \theta\in\R^m.
\end{equation}

\subsection{Identification with the Donsker--Varadhan rate}
\label{sec:DV}

We now identify \(\widehat I_h\) with the contraction of the continuous-time
level-two Donsker--Varadhan rate function \(J\), using the occupation measure
\(L_T=T^{-1}\int_0^T\delta_{X_s}\,ds\) of the diffusion \eqref{eq:sde}.

Let \(\Omega=C(\R;\R^d)\) be the path space with canonical coordinate
\(\omega(t)\). For \(t\in\R\), define the time shift \(\theta_t\) by
\((\theta_t\omega)(s)=\omega(s+t)\). Denote by
\[
 \cP_s(\Omega)
 =\{Q\in\cP(\Omega): Q\circ\theta_t^{-1}=Q,\ \forall t\in\R\}
\]
the set of shift-invariant probability measures on \(\Omega\).
For \(Q\in\cP_s(\Omega)\), let \(Q_0=Q(\omega(0)\in\cdot)\) denote its
time-zero marginal and let \(\mathcal G_{-\infty}^0=\sigma(\omega(s):s\le0)\)
denote the past \(\sigma\)-algebra.
The specific relative entropy per unit physical time is defined by
\begin{equation}\label{eq:entropy}
 \mathcal H(Q)=
 \E_Q\!\left[
 \Ent\!\left(
 Q(\omega|_{[0,1]}\in\cdot\mid\mathcal G_{-\infty}^0)
 \,\middle\|\,
 \Prob_{\omega(0)}(X|_{[0,1]}\in\cdot)
 \right)\right],
\end{equation}
where \(\Ent(\nu\|\mu)=\int\log(d\nu/d\mu)\,d\nu\) if \(\nu\ll\mu\) and
\(+\infty\) otherwise.
Here, \(Q(\omega|_{[0,1]}\in\cdot\mid\mathcal G_{-\infty}^0)\) denotes
a regular conditional distribution of \(\omega|_{[0,1]}\) given
\(\mathcal G_{-\infty}^0\) under \(Q\) and is therefore a
\(\mathcal G_{-\infty}^0\)-measurable random probability measure on
\(C([0,1];\R^d)\).
The continuous-time Donsker--Varadhan functional is then
\begin{equation}\label{eq:J}
 J(\mu)=\inf\{\mathcal H(Q):Q\in\cP_s(\Omega),\ Q_0=\mu\},
 \qquad \mu\in\cP(\R^d);
\end{equation}
see \cite[Section~2, p.~801]{WXX}.

We recall the following hyper-exponential recurrence criterion due to
Wu \cite[Theorem~2.1]{Wu} (see also \cite[Theorem~2.1]{WXX}), stated
here in the form needed below.

\begin{proposition}[Hyper-exponential recurrence criterion]\label{prop:wu}
Let \(X\) be a nonexplosive diffusion on \(\R^d\) with a strong Feller
transition semigroup. Assume that \(X\) is topologically transitive,
in the sense that
\[
 \int_0^\infty e^{-t}\Prob_x(X_t\in O)\,dt>0
\]
for every \(x\in\R^d\) and every nonempty open set \(O\subset\R^d\).
For a compact set \(K\subset\R^d\), define
\[
 \zeta_K=\inf\{t\ge0:X_t\in K\},\qquad
 \zeta_K^{(1)}=\inf\{t\ge1:X_t\in K\}.
\]
Suppose that for every \(r>0\) there exists a compact set \(K_r\subset\R^d\)
such that
\begin{equation}\label{eq:recurrence}
 \sup_{x\in C}\E_x\!\left[e^{r\zeta_{K_r}}\right]<\infty
 \quad\text{for every compact }C\subset\R^d,\qquad
 \sup_{x\in K_r}\E_x\!\left[e^{r\zeta_{K_r}^{(1)}}\right]<\infty.
\end{equation}
Then, for every \(x\in\R^d\), the occupation measures \((L_T)_{T>0}\)
under \(\Prob_x\) satisfy an LDP on \(\cP(\R^d)\) equipped with the weak
topology, with speed \(T\) and good convex rate function \(J\) defined in \eqref{eq:J}.
\end{proposition}

Under the assumptions of Proposition~\ref{prop:wu}, Wu's variational
formula \cite[Lemma~A.1, Eq.~(A.2a)]{Wu} expresses \(J(\mu)\) as a
pointwise supremum of affine functions of \(\mu\), which proves the
convexity of \(J\).

\begin{remark}
Since \(\R^d\) is locally compact, Wu's theorem \cite[Theorem~2.1]{Wu}
further shows that, under the strong Feller and topological transitivity
assumptions, the LDP for \((L_T)_{T>0}\) in the \(\tau\)-topology
(the topology of convergence against bounded measurable functions)
is equivalent to the LDP in the weak topology. Here both LDPs are
understood uniformly over initial points in compact sets and have the
same good convex rate function \(J\).
In the \(\tau\)-topology, the lower and upper bounds apply,
respectively, to open and closed sets in the \(\sigma\)-algebra
\[
 \mathcal M^\tau
 =\sigma\bigl(\mu\mapsto\mu(f): f\text{ is bounded and Borel measurable}\bigr),
\]
as in \cite[Theorem~2.1(a)]{Wu}.
In what follows, we only need the LDP in the weak topology.
\end{remark}

\begin{proposition}\label{prop:continuous-DV}
For every \(x\in\R^d\), the occupation measures \((L_T)_{T>0}\) under
\(\Prob_x\) satisfy an LDP on \(\cP(\R^d)\) equipped with the weak topology,
with speed \(T\) and good convex rate function \(J\) defined in \eqref{eq:J}.
Moreover, \eqref{eq:sde} admits a
unique invariant probability measure \(\pi\), which satisfies
\(\pi(V_\alpha)<\infty\) for all \(0<\alpha\le\alpha_*\).
\end{proposition}
\begin{proof}
The diffusion \(X\) is nonexplosive by the well-posedness result in Section~\ref{sec:lyapunov}.
Taking \(g=0\) in Lemma~\ref{lem:kernel}\textup{\ref{it:equicont}} gives
the strong Feller property. Moreover,
Lemma~\ref{lem:kernel}\textup{\ref{it:support}} implies that
\[
 \Prob_x(X_t\in O)>0
\]
for every \(t>0\), \(x\in\R^d\), and nonempty open set \(O\subset\R^d\).
Integrating against \(e^{-t}\,dt\) over \((0,\infty)\) gives the
topological transitivity required in Proposition~\ref{prop:wu}.

Fix \(0<\alpha\le\alpha_*\). Given any
\(r>0\), the Lyapunov drift bound \eqref{eq:LV} allows us to pick a closed ball
\(K_r\) centered at the origin large enough that
\[
 \cL V_\alpha(x)\le -r V_\alpha(x),\qquad x\in K_r^c.
\]
We claim that
\begin{equation}\label{eq:hitting}
 \E_x\!\left[e^{r\zeta_{K_r}}\right]\le V_\alpha(x),
 \qquad x\in\R^d.
\end{equation}
If \(x\in K_r\), then \(\zeta_{K_r}=0\), so the bound follows from
\(V_\alpha(x)\ge1\). Suppose now that \(x\notin K_r\).
For each integer \(n>|x|\), let \(\zeta_n=\inf\{s\ge0:|X_s|\ge n\}\).
Applying It\^o's formula to \(e^{rt}V_\alpha(X_t)\) up to
\(t\wedge\zeta_{K_r}\wedge\zeta_n\) and taking expectations, we obtain
\[
 \begin{aligned}
 &\E_x\!\left[
 e^{r(t\wedge\zeta_{K_r}\wedge\zeta_n)}
 V_\alpha(X_{t\wedge\zeta_{K_r}\wedge\zeta_n})
 \right]\\
 &\quad=V_\alpha(x)+\E_x\!\int_0^{t\wedge\zeta_{K_r}\wedge\zeta_n}
 e^{rs}(rV_\alpha+\cL V_\alpha)(X_s)\,ds
 \le V_\alpha(x).
 \end{aligned}
\]
Here the stopped stochastic integral has zero mean since its integrand is
bounded on \([0,t]\), and the drift is nonpositive before \(\zeta_{K_r}\).
Since \(\zeta_n\uparrow\infty\) almost surely, Fatou's lemma and
\(V_\alpha\ge1\) yield
\[
 \E_x\!\left[e^{r(t\wedge\zeta_{K_r})}\right]\le V_\alpha(x).
\]
Letting \(t\to\infty\) and applying the monotone convergence theorem proves
\eqref{eq:hitting}.

Thus \(\zeta_{K_r}<\infty\) almost surely. Since \(V_\alpha\) is bounded
on compact sets, \eqref{eq:hitting} verifies the first condition in
\eqref{eq:recurrence}. For the second, let \(\cF_1=\sigma(X_s:0\le s\le1)\).
By the tower property, the Markov property at time \(1\), and \eqref{eq:hitting},
\[
 \E_x\!\left[e^{r\zeta_{K_r}^{(1)}}\right]
 =e^r\E_x\!\left[\E_x\!\left[e^{r(\zeta_{K_r}^{(1)}-1)}\mid\cF_1\right]\right]
 =e^r\E_x\!\left[\E_{X_1}\!\left[e^{r\zeta_{K_r}}\right]\right]
 \le e^r\E_x[V_\alpha(X_1)],
\]
which is bounded on \(K_r\) by \eqref{eq:exact-moment}. Thus
\eqref{eq:recurrence} holds. Proposition~\ref{prop:wu} therefore yields
the LDP for \((L_T)_{T>0}\) with speed \(T\) and good convex rate function \(J\).

Finally, by \eqref{eq:exact-moment}, the family of probability measures
\[
 \mu_T^x:=\frac{1}{T}\int_0^T\Prob_x(X_s\in\cdot)\,ds,
 \qquad T>0,
\]
is tight. By the Feller property and the Krylov--Bogoliubov theorem,
any weak limit point of \(\mu_T^x\) as \(T\to\infty\) is an invariant
probability measure. The strong Feller property and irreducibility established
in Lemma~\ref{lem:kernel} with \(g=0\) imply the uniqueness of the invariant
probability measure \(\pi\). Since \(V_\alpha\) is nonnegative and continuous,
the Portmanteau theorem and \eqref{eq:exact-moment} yield
\[
 \pi(V_\alpha)
 \le\sup_{T>0}\mu_T^x(V_\alpha)
 \le\sup_{t\ge0}\E_x[V_\alpha(X_t)]<\infty.
 \qedhere
\]
\end{proof}

\begin{proposition}\label{prop:rate-identification}
The convex-dual rate function \(\widehat I_h\) in Proposition~\ref{prop:GE}
coincides with \(I_h\) in \eqref{eq:rate}.
\end{proposition}
\begin{proof}
Since \(h\) is bounded and continuous, the map \(\mu\mapsto\mu(h)\) is
continuous on \(\cP(\R^d)\) with respect to the weak topology.
Applying the contraction principle to
Proposition~\ref{prop:continuous-DV} shows that the continuous temporal
averages \(T^{-1}\int_0^T h(X_s)\,ds = L_T(h)\) satisfy a good LDP on \(\R^m\)
with speed \(T\) and rate function
\[
 I_h(z)=\inf\{\,J(\mu):\mu\in\cP(\R^d),\ \mu(h)=z\,\}.
\]
Since \(J\) is convex and the map \(\mu\mapsto\mu(h)\) is affine,
\(I_h\) is convex. It is also lower semicontinuous as a rate function.

Moreover, since \(h\) is bounded, \(L_T(h)\) takes values in the compact
set \(\overline{\operatorname{co}}\,h(\R^d)\). For each \(\theta\in\R^m\), the continuous
function \(z\mapsto\ip{\theta}{z}\) is bounded on this set, so the
required tail condition holds. Combining \eqref{eq:Psi-g} with Varadhan's
integral lemma \cite[Theorem~4.3.1, p.~137]{DZ}, we obtain
\[
 \Lambda_h(\theta)=\Psi(h_\theta)=\lim_{T\to\infty}\frac1T\log\E_x\!\left[e^{T\ip{\theta}{L_T(h)}}\right]=\sup_{z\in\R^m}\{\ip{\theta}{z}-I_h(z)\}.
\]
Thus \(\Lambda_h=I_h^*\). By the duality lemma \cite[Lemma~4.5.8, p.~152]{DZ},
we obtain \(\widehat I_h=\Lambda_h^*=I_h^{**}=I_h\).
\end{proof}

\begin{proof}[Proof of Theorem~\ref{thm:main}]
Proposition~\ref{prop:GE} establishes the full numerical LDP at speed
\(t_\tau=n_\tau\tau\) with rate function \(\widehat I_h=\Lambda_h^*\).
Proposition~\ref{prop:rate-identification} identifies \(\widehat I_h\)
with \(I_h\) in \eqref{eq:rate}, which also gives \eqref{eq:LF}.

Taking \(g=h_\theta\) in \eqref{eq:Psi-g} shows that the limit in
\eqref{eq:continuous-pressure} equals \(\log r(S_{h_\theta})\) for every
initial point \(x\in\R^d\). By Lemma~\ref{lem:scgf-c1},
\(\Lambda_h\in C^1(\R^m)\). Since \(\Lambda_h\) is independent of \(x\),
so is \(I_h=\Lambda_h^*\).

It remains to show that \(I_h\) has a unique zero at \(\pi(h)\).
At \(\theta=0\), the potential \(h_0\) is identically zero, so
\eqref{eq:Psi-g} gives \(r(S_{h_0})=1\). Since
\(S_{h_0}=\mathsf P_1^0\) and \(\pi\) is invariant with
\(\pi(V_\eta)<\infty\) by Proposition~\ref{prop:continuous-DV}, we may take
\(\phi_{h_0}=\one\) and \(\nu_{h_0}=\pi\) in Lemma~\ref{lem:principal}. The derivative formula in
Lemma~\ref{lem:scgf-c1} and stationarity under \(\pi\) give, for
every \(v\in\R^m\),
\[
 D\Lambda_h(0)[v]
 =\int_{\R^d}\E_x\!\left[\int_0^1\ip{v}{h(X_s)}\,ds\right]\pi(dx)
 =\ip{v}{\pi(h)}.
\]
Thus \(\nabla\Lambda_h(0)=\pi(h)\). Since \(I_h=\Lambda_h^*\) and
\(\Lambda_h(0)=0\), the equivalence of (a) and (d) in
\cite[Theorem~23.5]{Rockafellar} implies that
\[
 I_h(z)=0 \quad\Longleftrightarrow\quad z\in\partial\Lambda_h(0).
\]
By the differentiability of \(\Lambda_h\) and \cite[Theorem~25.1]{Rockafellar},
we have \(\partial\Lambda_h(0)=\{\nabla\Lambda_h(0)\}=\{\pi(h)\}\).
Hence, \(I_h\) has a unique zero at \(\pi(h)\).
\end{proof}

\subsection{A generator characterization of the rate}
\label{sec:generator-domain}

In their study of occupation measures of continuous-time Markov processes
on \(\mathcal X\), Donsker and Varadhan~\cite[Section~7, p.~440]{DV76}
express the rate function as the supremum of
\(-\int_{\mathcal X}(\cL u/u)\,d\mu\) over positive functions \(u\) in
the domain of the generator \(\cL\).

For diffusions on \(\R^d\), Dupuis and Lipshutz~\cite[Theorem~3.3 and Remark~3.4]{DL18}
use weak convergence methods to derive a dual representation of the rate
function as the infimum of a quadratic control cost subject to an invariance
constraint.

Ferr\'e and Stoltz~\cite[Proposition~3.1, p.~14]{FerreStoltz} establish
the Donsker--Varadhan formula for diffusions using positive continuous
test functions \(u\) in a weighted extended generator domain. They allow
the ratio \(\cL u/u\) to be measurable and possibly unbounded, subject to
\[
 \sup_{x\in\mathcal X}\frac{|\cL u(x)|}{u(x)\,\kappa(x)}<\infty
\]
for a prescribed weight \(\kappa\ge1\). Their Assumption~2.5 requires
\(b\) and \(\sigma\) to be \(C^\infty\), with the coefficients and all
their derivatives of at most polynomial growth.

Under the strong dissipativity and uniform ellipticity conditions of
Assumption~\ref{ass:main}, we work with \(b\in C^4(\R^d)\) and
\(\sigma\in C_b^4(\R^d)\). Following the approach of Ferr\'e and Stoltz,
we show that the formula for \(J\) holds on the domain weighted by
\(V_\eta\) even when we restrict the test functions to those satisfying
\(\cL u/u\in C_b(\R^d)\).

We say that \(u\in\Ceta\) belongs to the extended domain
\(\mathcal D_\eta(\cL)\) if there exists a continuous function \(v\in\Ceta\)
such that, for all \(t>0\) and \(x\in\R^d\),
\begin{equation}\label{eq:extended-domain}
 \int_0^t\mathsf P_s^0|v|(x)\,ds<\infty,\qquad
 \mathsf P_t^0 u(x)=u(x)+\int_0^t\mathsf P_s^0 v(x)\,ds.
\end{equation}
Since \(\eta<\alpha_*/2\), we may take \(p=\alpha_*/(2\eta)>1\).
For each \(x\in\R^d\), \eqref{eq:exact-moment} gives
\[
 \sup_{s\ge0}\E_x|v(X_s)|^p
 \le \|v\|_\eta^p\sup_{s\ge0}\E_x V_{\alpha_*/2}(X_s)<\infty.
\]
Thus \(\{v(X_s):s\ge0\}\) is uniformly integrable. By continuity of \(v\)
and the sample paths of \(X\), \(v(X_s)\to v(x)\) almost surely under
\(\Prob_x\) as \(s\downarrow0\). Hence
\(\mathsf P_s^0v(x)\to v(x)\).
It follows from \eqref{eq:extended-domain} that
\[
 v(x)=\lim_{t\downarrow0}
 \frac{\mathsf P_t^0u(x)-u(x)}{t}.
\]
Thus \(v\) is uniquely determined by \(u\). We denote the extended generator
by the same symbol \(\cL\) and define \(\cL u:=v\). This notation is
consistent with \eqref{eq:generator}, since the two operators agree on
\(C_c^\infty(\R^d)\) by It\^o's formula.
Define the admissible test-function
class
\begin{equation}\label{eq:D-plus}
 \mathcal D_\eta^+=
 \{u\in\mathcal D_\eta(\cL):u>0,\ \cL u/u\in C_b(\R^d)\}.
\end{equation}
Notice that the quotient \(\cL u/u\) is explicitly required to be continuous
and bounded, so \(\mathcal D_\eta^+\) is a specific weighted extended-generator
domain rather than the set of all positive smooth functions.

\begin{lemma}\label{lem:common-groundstate}
For every \(g\in C_b(\R^d)\), the principal eigenfunction \(\phi_g\) from
Lemma~\ref{lem:principal} satisfies
\begin{equation}\label{eq:groundstate-semigroup}
 \mathsf P_t^g\phi_g=e^{t\Psi(g)}\phi_g,\qquad t\ge0,
\end{equation}
and
\begin{equation}\label{eq:groundstate-generator}
 \phi_g\in\mathcal D_\eta^+,\qquad
 \cL\phi_g=(\Psi(g)-g)\phi_g.
\end{equation}
\end{lemma}
\begin{proof}
Remark~\ref{rem:continuous-potentials} extends Lemma~\ref{lem:principal}
and the strong Feller property of Lemma~\ref{lem:kernel}\textup{\ref{it:equicont}}
to every \(g\in C_b(\R^d)\). Arguing as in the proof of Lemma~\ref{lem:compact}
and using \eqref{eq:exact-moment}, we obtain
\(\mathsf P_t^g(\Eeta)\subseteq\Eeta\) for every \(t>0\). The semigroup property gives
\(\mathsf P_t^g S_g=S_g\mathsf P_t^g\). Hence
\[
 S_g(\mathsf P_t^g\phi_g)
 =\mathsf P_t^g(S_g\phi_g)
 =r(S_g)\mathsf P_t^g\phi_g.
\]
Since \(r(S_g)\) is a simple eigenvalue by Lemma~\ref{lem:principal}
and both \(\phi_g\) and \(\mathsf P_t^g\phi_g\) are strictly positive,
there exists a scalar \(c(t)>0\) such that
\(\mathsf P_t^g\phi_g=c(t)\phi_g\). The semigroup property implies \(c(t+s)=c(t)c(s)\).
Fix \(x\in\R^d\). By the boundedness of \(g\), the continuity of \(\phi_g\)
and the sample paths of \(X\), and the same uniform integrability argument
as in the paragraph following \eqref{eq:extended-domain}, we have
\[
 c(t)=\frac{\mathsf P_t^g\phi_g(x)}{\phi_g(x)}
 \longrightarrow 1=c(0)
 \quad\text{as }t\downarrow0.
\]
Since \(c(1)=r(S_g)=e^{\Psi(g)}\), we obtain
\(c(t)=e^{t\Psi(g)}\), proving \eqref{eq:groundstate-semigroup}.

Next, by the boundedness of \(g\) and \eqref{eq:exact-moment}, the Duhamel identity
\[
 \mathsf P_t^g f
 =\mathsf P_t^0 f+
       \int_0^t\mathsf P_s^0\bigl(g\,\mathsf P_{t-s}^g f\bigr)\,ds
\]
holds for every \(f\in\Ceta\). Applying this identity to \(f=\phi_g\) and
using \eqref{eq:groundstate-semigroup}, we obtain
\[
 \mathsf P_t^0\phi_g
 =e^{t\Psi(g)}\phi_g-
       \int_0^t e^{(t-s)\Psi(g)}\mathsf P_s^0(g\phi_g)\,ds.
\]
Multiplying both sides by \(e^{-t\Psi(g)}\) and differentiating with respect
to \(t\) at each fixed \(x\), we obtain
\[
 \frac{d}{dt}\mathsf P_t^0\phi_g
 =\Psi(g)\mathsf P_t^0\phi_g
 -\mathsf P_t^0(g\phi_g)
 =\mathsf P_t^0\bigl((\Psi(g)-g)\phi_g\bigr).
\]
Integrating from \(0\) to \(t\) yields
\[
 \mathsf P_t^0\phi_g
 =\phi_g+\int_0^t
          \mathsf P_s^0\bigl((\Psi(g)-g)\phi_g\bigr)\,ds.
\]
Since \(|(\Psi(g)-g)\phi_g|\le C V_\eta\), the integrability condition in
\eqref{eq:extended-domain} holds. Moreover, \(\phi_g>0\) and
\(\cL\phi_g/\phi_g=\Psi(g)-g\in C_b(\R^d)\), which establishes
\eqref{eq:groundstate-generator}.
\end{proof}

\begin{proposition}[Donsker--Varadhan generator representation]
\label{prop:generator-DV}
For every \(\mu\in\cP(\R^d)\),
\begin{equation}\label{eq:generator-DV}
 J(\mu)
 =\sup_{u\in\mathcal D_\eta^+}
       \left\{-\int_{\R^d}\frac{\cL u}{u}\,d\mu\right\}.
\end{equation}
\end{proposition}
\begin{proof}
For \(g\in C_b(\R^d)\), the map \(\mu\mapsto\mu(g)\) is bounded and
continuous in the weak topology. Proposition~\ref{prop:continuous-DV} and
Varadhan's integral lemma \cite[Theorem~4.3.1]{DZ} therefore give
\(\Psi(g)=\sup_{\mu\in\cP(\R^d)}\{\mu(g)-J(\mu)\}\). Extending \(J\) by \(+\infty\) outside \(\cP(\R^d)\) on the
space of finite signed Borel measures (endowed with the weak topology induced
by \(C_b(\R^d)\)), the extended functional is proper, convex, and lower
semicontinuous. Fenchel--Moreau duality \cite[Lemma~4.5.8, p.~152]{DZ} therefore yields
\begin{equation}\label{eq:J-dual}
 J(\mu)=\sup_{g\in C_b(\R^d)}\{\mu(g)-\Psi(g)\}.
\end{equation}

For any \(g\in C_b(\R^d)\), Lemma~\ref{lem:common-groundstate} provides
\(u=\phi_g\in\mathcal D_\eta^+\) with \(-\cL u/u=g-\Psi(g)\). Substituting
this into \eqref{eq:J-dual} immediately shows that the right-hand side of
\eqref{eq:generator-DV} is at least \(J(\mu)\).

For the reverse inequality, fix \(u\in\mathcal D_\eta^+\) and set
\(g=-\cL u/u\in C_b(\R^d)\). Because \(u,\cL u\in\Ceta\),
\eqref{eq:exact-moment} ensures
\(\E_x|u(X_t)|+\E_x\int_0^t|\cL u(X_r)|\,dr<\infty\) for every \(t>0\). Define
\[
 M_t^u=u(X_t)-u(x)-\int_0^t\cL u(X_r)\,dr.
\]
By the Markov property, conditional Fubini, and \eqref{eq:extended-domain}, we
have for \(0\le s\le t\),
\[
 \E_x[M_t^u-M_s^u\mid\cF_s]
 =\left(\mathsf P_{t-s}^0 u-u-
        \int_0^{t-s}\mathsf P_r^0\cL u\,dr\right)(X_s)=0,
\]
so \(M^u\) is a continuous martingale with respect to the natural filtration
\((\cF_t)\). Set \(Z_t^u=e^{\int_0^t g(X_r)\,dr}u(X_t)\). The exponential
factor is continuous and has finite variation, so its quadratic covariation
with \(u(X_t)\) vanishes. Integration by parts and \(\cL u+gu=0\) give
\[
 dZ_t^u
 =e^{\int_0^t g(X_r)\,dr}
  \bigl[(\cL u+gu)(X_t)\,dt+dM_t^u\bigr]
 =e^{\int_0^t g(X_r)\,dr}\,dM_t^u.
\]
Since \(Z_0^u=u(x)\), integrating yields
\[
 Z_t^u=u(x)+\int_0^t e^{\int_0^s g(X_r)\,dr}\,dM_s^u.
\]
Hence \(Z^u\) is a nonnegative local martingale and therefore a supermartingale.
By \eqref{eq:FK}, for every \(x\in\R^d\) and \(t\ge0\),
\[
 \mathsf P_t^g u(x)=\E_x[Z_t^u]\le Z_0^u=u(x).
\]
In particular, \(S_g u=\mathsf P_1^g u\le u\).
By the proof of Lemma~\ref{lem:principal}, the positive eigenmeasure
\(\nu_g\) satisfies \(\nu_g(V_\eta)<\infty\). Hence
\[
 0<\nu_g(u)\le\|u\|_\eta\nu_g(V_\eta)<\infty.
\]
Integrating \(S_g u\le u\) against \(\nu_g\) yields
\[
 r(S_g)\nu_g(u)=\nu_g(S_g u)\le\nu_g(u).
\]
Thus \(r(S_g)\le1\) and consequently \(\Psi(g)\le0\).
Equation~\eqref{eq:J-dual} then gives
\[
 J(\mu)\ge\mu(g)-\Psi(g)\ge\mu(g)=-\int_{\R^d}\frac{\cL u}{u}\,d\mu.
\]
Taking the supremum over \(u\in\mathcal D_\eta^+\) concludes the proof.
\end{proof}

Combining \eqref{eq:rate} and \eqref{eq:generator-DV} expresses the numerical
rate function directly in terms of the state-dependent generator \(\cL\) on the
weighted domain \(\mathcal D_\eta^+\).

\section{A multiplicative-noise example}
\label{sec:example}
In this section, we present a concrete one-dimensional example featuring a superlinear
drift and nonconstant diffusion, where the Donsker--Varadhan function $J$ has an explicit expression. Consider
\begin{equation}\label{eq:example}
 b(x)=-x^3-2x,\qquad
 \sigma(x)=1+\frac14\tanh x.
\end{equation}
Then \(b'(x)=-3x^2-2\le-2\), 
$ \frac34\le\sigma(x)\le\frac54,$ and
 $|\sigma'(x)|\le\frac14.$
All derivatives of \(\sigma\) are bounded and those of \(b\) grow polynomially,
so \eqref{eq:example} satisfies Assumption~\ref{ass:main} with \(c=2\),
\(L_\sigma=1/4\), and \(a_0=9/16\). The BEM update reads
\[
 Y_{k+1}+\tau(Y_{k+1}^3+2Y_{k+1})
 =Y_k+\left(1+\frac14\tanh Y_k\right)\Delta B_k.
\]
Since the left-hand side is strictly increasing and maps \(\R\) onto \(\R\) as
a function of \(Y_{k+1}\), each step has a unique real solution. Any bounded
Lipschitz observable, such as \(h(x)=\tanh x\), falls under
Theorem~\ref{thm:main}.

In this one-dimensional setting, the rate function admits an explicit Dirichlet
form representation. Write \(a=\sigma^2\). The invariant probability measure
\(\pi(dx)=p(x)\,dx\) has a density satisfying the stationary
Fokker--Planck equation \cite[Lemma~4.16, Eq.~(4.70), p.~125]{Khasminskii}
\[
 -(bp)' + \tfrac12(ap)''=0.
\]
Integrating once gives \((ap)'=2bp+C\). If \(C>0\), then \((ap)'\ge C\)
on \((-\infty,0)\), forcing \(ap\) to be negative for sufficiently large
negative \(x\). Similarly, \(C<0\) would imply \((ap)'\le C\) on
\((0,\infty)\), again contradicting \(ap\ge0\). Thus \(C=0\).
Solving \((ap)'=2bp\) and normalizing gives
\begin{equation}\label{eq:example-pi}
 p(x)=\frac1Z\,\frac1{a(x)}
       \exp\left\{\int_0^x\frac{2b(y)}{a(y)}\,dy\right\},
\end{equation}
where \(Z<\infty\) since \(9/16\le a\le25/16\) and
\(\int_0^x 2b(y)/a(y)\,dy\le-(16/25)(x^4/2+2x^2)\).

Since \((ap)'=2bp\), it follows from \eqref{eq:generator} that the generator
admits the divergence form
\[
 \cL f=bf'+\frac12af''=\frac1{2p}(apf')'.
\]
For any \(f,g\in C_c^\infty(\R)\), integration by parts gives
\[
 \langle\cL f,g\rangle_{L^2(\pi)}
 =-\frac12\int_{\R}a(x)f'(x)g'(x)\,\pi(dx)
 =\langle f,\cL g\rangle_{L^2(\pi)}.
\]
To apply Kent's symmetry criterion, set
\[
 A=\frac a2,\qquad B=b-\frac{a'}4,\qquad u=p\sqrt A.
\]
Then \(\cL f=\sqrt A\,(\sqrt A\,f')'+Bf'\), and \(u\) is the strictly
positive \(C^2\) density of \(\pi\) with respect to Kent's reference measure
\(A(x)^{-1/2}\,dx\). The identity \((ap)'=2bp\) is equivalent to
\(Au'=Bu\), the detailed balance equation in \cite[Eq.~(4.3)]{Kent}.
Hence \cite[Theorem~4.1]{Kent} implies that the transition semigroup
\((\mathsf P_t^0)_{t\geq0}\) is symmetric on \(L^2(\pi)\).

The associated Dirichlet form is given by
\[
 \mathcal E(f,f)=\frac12\int_{\R}a(x)|f'(x)|^2\,\pi(dx),
 \qquad f\in\mathcal D(\mathcal E),
\]
where, since \(a\) is bounded above and away from zero,
\[
 \mathcal D(\mathcal E)=H^1(\pi)
 :=\{f\in L^2(\pi):f'\in L^2(\pi)\},
\]
with \(f'\) denoting the weak derivative. This follows from
\cite[Remark~2.3]{GLWY} by applying the change of variables
\(y=\int_0^x\sqrt{2/a(s)}\,ds\), which transforms the diffusion into
one with constant diffusion coefficient.

By \cite[Definition~2.1 and Remark~2.2]{GLWY},
the Donsker--Varadhan functional satisfies
\[
 J(f^2\pi)=\mathcal E(f,f),\qquad
 f\in\mathcal D(\mathcal E),\quad f\ge0,\quad \pi(f^2)=1,
\]
and \(J(\mu)=+\infty\) otherwise. By Theorem~\ref{thm:main}, the
temporal-average rate function is therefore
\begin{equation}\label{eq:example-rate}
 I_h(z)=
 \inf_{\substack{f\in\mathcal D(\mathcal E),\ f\ge0\\
                  \pi(f^2)=1,\ \pi(hf^2)=z}}
       \frac12\int_{\R}
       \left(1+\frac14\tanh x\right)^2|f'(x)|^2\,\pi(dx).
\end{equation}

\section{Concluding remarks}\label{sec:conclusion}

We have shown that the BEM scheme preserves the large deviation rate function
for temporal averages of a class of SDEs, in the case of bounded Lipschitz observables. Our result covers SDEs
with strongly dissipative, possibly superlinear drift and bounded, uniformly
elliptic multiplicative noise. Whenever \(\tau\downarrow0\) and
\(t_\tau=n_\tau\tau\to\infty\), Theorem~\ref{thm:main} gives a full LDP
with speed \(t_\tau\). The common good convex rate function is the contraction
of the Donsker--Varadhan functional of the underlying diffusion. A key step
in the proof is the construction of a global supersolution and a compactly
supported subsolution. Together with the uniform weighted bounds in
Lemma~\ref{lem:weighted} and the locally uniform convergence in
Lemma~\ref{lem:FK-consistency}, these functions allow us to establish
the long-time exponential growth bounds for the discrete Feynman--Kac
operators in Proposition~\ref{prop:uniform-growth}.

We conclude with three remarks on the scope of our results and possible extensions.
\begin{enumerate}
	\item \emph{Joint small-step and long-time limit.} The bounds in
Proposition~\ref{prop:uniform-growth} are uniform in the number of blocks.
This allows us to prove the convergence of the scaled cumulant generating
functions in Proposition~\ref{prop:joint} whenever \(\tau\downarrow0\) and
\(n_\tau\tau\to\infty\). Our approach requires neither a spectral gap for
\(S_{\tau,g}\) nor convergence of \(S_{\tau,g}\) to \(S_g\) in operator norm.
It also avoids the need to establish exponential equivalence between the
numerical and continuous-time averages.
	\item \emph{Role of uniform ellipticity.} Lemma~\ref{lem:kernel} uses uniform ellipticity \eqref{eq:elliptic} to establish
local equicontinuity and irreducibility of the continuous Feynman--Kac semigroup.
Together with the weighted bounds of Lemma~\ref{lem:weighted}, local equicontinuity
yields compactness of \(S_g\) on \(\Eeta\), while irreducibility ensures that
\(S_g f>0\) for every nonzero \(f\in\Eeta\) with \(f\ge0\)
(Lemma~\ref{lem:compact}). These properties are used to prove the algebraic
simplicity of \(r(S_g)\) in Lemma~\ref{lem:principal} and the strict inequality
\(S_gv_\delta>r_-v_\delta\) in the construction of a compactly supported
subsolution in Lemma~\ref{lem:lower}. For \(g=0\), Proposition~\ref{prop:continuous-DV}
also uses Lemma~\ref{lem:kernel} to establish the LDP for the continuous-time
occupation measures and the uniqueness of the invariant probability measure.
For degenerate diffusions, a possible approach is to establish the local
equicontinuity in Lemma~\ref{lem:kernel}\textup{\ref{it:equicont}} via
H\"ormander-type regularity estimates and the irreducibility in
Lemma~\ref{lem:kernel}\textup{\ref{it:support}} via the Stroock--Varadhan
support theorem combined with suitable controllability conditions.
	\item \emph{Boundedness of the observable.} The boundedness of \(h\) ensures
that \(\Lambda_h\) is finite on all of \(\R^m\), so the steepness condition
(see \cite[Definition~2.3.5(c)]{DZ}) is automatically satisfied.
For unbounded observables, such as those with polynomial growth, additional
exponential moment estimates would be needed. Moreover, the effective domain
of \(\Lambda_h\) may be a proper subset of \(\R^m\), in which case the
steepness condition would require separate verification.
\end{enumerate}

\section*{Acknowledgment}
This work was supported by the National Natural Science Foundation of China (Nos.\ 12671472 and 12201228) and the Fundamental Research Funds for the Central Universities (No.\ 2026BRSXB006). The author acknowledges that the AI tool GPT-6.2 Astra was used to improve the language of the manuscript and to assist in completing the proofs of Lemma~\ref{lem:principal} and Proposition~\ref{prop:generator-DV}. The author independently checked, revised, and finalized all mathematical statements, proofs, and references and bears full responsibility for the content of the paper.

\end{document}